\documentclass[preprint,12pt]{elsarticle}
\usepackage{xcolor}
\newcommand{\twoline}[2]{\begin{tabular}[b]{@{}c@{}}#1\\\relax #2\end{tabular}}%

\usepackage{amssymb}
\usepackage{mathrsfs}
\usepackage{amsmath}
\usepackage{bm}
\usepackage{upgreek} %
\usepackage{amsfonts}
\usepackage{graphicx}
\usepackage[ruled,vlined]{algorithm2e}%
\usepackage{setspace}
\usepackage{subcaption}
\usepackage{multirow}
\usepackage{booktabs}
\usepackage{array} %
\usepackage{placeins}%
\usepackage{float}%
\usepackage[colorlinks,citecolor=blue,linkcolor=blue,urlcolor=blue]{hyperref}%

\journal{Computer Methods in Applied Mechanics and Engineering}
\date{}%

\biboptions{sort&compress}%
\begin{document}

\begin{frontmatter}

\title{Higher-order isogeometric phase-field modeling of brittle fatigue fracture: {a spatial acceleration complementary to cycle jumping}}

\author[inst1]{Luigi Greco\corref{cor1}}
\ead{luigi.greco@unipv.it}
\cortext[cor1]{Corresponding author.}

\author[inst2]{Lars Radtke}
\ead{lars.radtke@uni-rostock.de}

\author[inst1]{Massimo Carraturo}
\ead{massimo.carraturo@unipv.it}

\author[inst3]{Ernst Rank}
\ead{ernst.rank@tum.de}

\author[inst1]{Alessandro Reali}
\ead{alessandro.reali@unipv.it}

\author[inst1]{Simone Morganti}
\ead{simone.morganti@unipv.it}

\affiliation[inst1]{organization={Department of Civil Engineering and Architecture, University of Pavia},
            addressline={Via A. Ferrata 3},
            city={Pavia},
            postcode={27100},
            country={Italy}}

\affiliation[inst2]{organization={Chair of Structural Mechanics, University of Rostock},
            addressline={Albert-Einstein-Str. 2},
            city={Rostock},
            postcode={18059},
            country={Germany}}

\affiliation[inst3]{organization={TUM Institute for Advanced Study, Chair of Computing in Civil and Building Engineering, Technical University of Munich},
            addressline={Arcisstrasse 21},
            city={\unexpanded{München}},
            postcode={80333},
            country={Germany}}%

\begin{abstract}
{Phase-field simulations of fatigue crack propagation must resolve many loading cycles, and their cost is the product of two factors: the number of solved cycles and the cost of solving each. Established acceleration strategies, such as cycle-jump schemes, act on the temporal factor. This work follows a spatial route: the higher-order isogeometric phase-field model of brittle fracture is extended to fatigue} {to reduce the computational effort through the mesh coarsening allowed by the higher regularity of the functional and by the wider support of the fourth-order models}. On a single-edge-notched specimen, the second- and fourth-order models predict the same fatigue life. On a {standard compact-tension specimen, whose pin holes are embedded in a single {$C^{1}$-spline} patch by the finite cell method,} the model returns a Basquin response and a Paris law{. There, the lives of the two orders} {are comparable}. {On both specimens}{, the per-cycle cost of the fourth-order AT1 model is} {more than an order of magnitude lower} {than that of the second-order one}{{} on uniform meshes}{.} Such a spatial efficiency makes the cycle-by-cycle solution {affordable up to a few $10^{4}$ load cycles} on a single workstation. {Combined with an adaptive cycle-jump scheme, which reproduces the cycle-by-cycle lives, the spatial and the temporal savings multiply.}

\end{abstract}

\begin{highlights}
\item {We have extended the fourth-order isogeometric phase-field model to brittle fatigue}
\item {Fourth order predicts fatigue lives comparable to second order at a lower cost}
\item {Our fourth-order AT1 isogeometric model cuts the cost per cycle more than tenfold}
\item {With our model, Basquin and Paris responses are computed cycle by cycle on one PC}
\item {Finite cell method coupled with the fatigue model handles complex geometries easily}
\end{highlights}


\end{frontmatter}

\newcommand\xx{\mathbf{x}}
\newcommand\uu{\mathbf{u}}
\newcommand\vv{\dot{\mathbf{{u}}}}
\renewcommand\aa{\ddot{\mathbf{{u}}}}
\newcommand\ud{\mathbf{d}}
\newcommand\vh{\mathbf{v}}
\newcommand\ah{\mathbf{a}}
\newcommand\huu{\hat{\mathbf{u}}}
\newcommand\uuh{\mathbf{u}_h}
\newcommand\duu{\delta\mathbf{u}}
\newcommand\duuh{\delta\mathbf{u}_\hh}
\newcommand\dtuu{\dot{\mathbf{u}}}
\newcommand\dt{\Delta {t}}

\newcommand\dd{\mathrm{d}} %
\newcommand\hdd{\hat{d}}
\newcommand\pf{\bm{\upphi}}
\newcommand\ddh{d_h}
\newcommand\ddd{\delta\textrm{d}}
\newcommand\dddh{\delta\textrm{d}_\hh}
\newcommand\dtdd{\dot{\textrm{d}}}
\newcommand\strain{\bm{\upvarepsilon}}
\newcommand\stress{\bm{\upsigma}}
\newcommand\mtx[1]{\textrm{#1}}
\newcommand\hh{h}
\newcommand\un{_\mtx{n}}

\newcommand\ncp{{n}_{{sf}}}

\section{Introduction}

Fracture is among the most critical failure modes in engineering structures and
its predictive simulation has motivated a century of modeling efforts. The energy
competition introduced by Griffith was recast by Francfort and
Marigo~\cite{FrancfortMarigo1998} as a global energy minimization, from which
crack nucleation and propagation follow without \emph{ad hoc} criteria{. This formulation} was
made computationally tractable by Bourdin and co-workers~\cite{Bourdin2000,%
Bourdin2008} through an Ambrosio-Tortorelli regularization that smears the crack
over a length scale~$\ell_0$ by means of an auxiliary phase-field. Because it
reproduces nucleation, branching, coalescence, and merging on fixed meshes and
without explicit crack tracking, the phase-field approach has become one of the
most widely used tools for fracture {mechanics} simulation~\cite{Miehe2010b}{. The original
regularization, now termed AT2, was later complemented by the AT1 model, introduced through the
interpretation of the phase-field approach as a gradient-damage model with well-defined stability
criteria, and the two differ in the} regularized crack-surface density~\cite{PhamAmor2011}.

A recognized limitation of the standard second-order phase-field model is that its
accurate resolution requires a very fine mesh, and hence a high computational cost.
Higher-order formulations alleviate this issue by {supplementing the gradient term with the {bi-Laplacian} of the
phase-field, which smooths the damage profile and raises the rate of convergence under
mesh refinement~\cite{Borden2014},}
at the price of requiring at least $C^1$-continuous basis functions. This regularity is delivered
naturally by {Isogeometric Analysis (IGA)}~\cite{HUGHES20054135}, whose smooth spline
spaces make the discretization of high-order operators straightforward. Building
on this, it was recently shown that {higher-order} isogeometric phase-field models
attain the accuracy of second-order ones on substantially coarser meshes, and thus
at a lower computational cost{, in both quasi-static}~\cite{Greco2024,Greco2025}
{and dynamic~\cite{GRECO2026118513} brittle fracture, and that adaptive refinement with
truncated hierarchical B-splines further concentrates the degrees of freedom of the higher-order
model around the crack~\cite{Verhelst2026}}. 
{The $C^{1}$-continuity
required by the fourth-order functional is delivered naturally by a single spline patch, but requires
dedicated constructions across the interfaces of multi-patch geometries. Geometries with holes, such
as standard {ASTM fracture} specimens, can nevertheless be analyzed on one smooth tensor-product
patch by immersed approaches, in which the geometry is described by a level set and the cut cells are
integrated by adapted quadrature, as in the finite cell method~{\cite{Parvizian2007,Duster2008,Schillinger2015,Nagaraja2019}}
and in its isogeometric versions~\cite{Rank2012,Schillinger2012,Marussig2018,Ruess2013}.}

{In the fatigue
literature}, the progressive loss of material integrity under cyclic loading has been incorporated into the variational phase-field framework along two main lines~\cite{KalinaOverview2023}. In the first, a history variable accumulated over the loading cycles progressively degrades the fracture toughness~$G_c$, as in the phenomenological model of Alessi et al.~\cite{Alessi2018} and, most influentially, in the asymptotic framework of Carrara et al.~\cite{Carrara2020}, in the second, a fatigue contribution is added to the crack-driving force~\cite{Seiler2020,%
Schreiber2020}{. Alternatively, the phase-field evolution is made rate dependent through a
crack-growth viscosity calibrated on measured crack-growth rates~\cite{Lo2019}}.
{Both approaches reproduce the classical fatigue descriptors, namely the W\"ohler ($S$-$N$) curve, the crack-growth rate and the Paris law, without assuming any of them a priori: in contrast with crack-growth models that advance the crack by imposing a Paris law, phase-field models obtain the fatigue response as a result of the simulation. Palmgren-Miner accumulation and monotonic fracture are recovered as limiting cases~\cite{Carrara2020}, and the exponent of the Paris regime depends on the model parameters~\cite{Mesgarnejad2019,GrossmanPonemon2022}.} The {toughness-degradation framework~\cite{Alessi2018,Carrara2020}} has since been
extended to cyclic plasticity~\cite{Ulloa2021}{, to elastoplastic steels from the low- to the
high-cycle regime~\cite{Xue2026},} hydrogen-assisted
degradation~\cite{Golahmar2022} {and viscoelastic solids, there combined with a
fourth-order AT1 regularization~\cite{Hu2025},} and cast in continuous-cycle forms aimed at the
high-cycle regime~\cite{GrossmanPonemon2022,Tang2024}. {The principal obstacle of phase-field fatigue modeling,}
however, is cost: resolving each of the many cycles individually is prohibitively
expensive. {The need to contain the computational cost} has motivated dedicated \emph{temporal}-acceleration strategies,
foremost among them the cycle-jump techniques, which {advance} the analysis over many
cycles at once and have been a key enabler of the high-cycle regime, most recently
through the fully adaptive, parameter-free scheme of Heinzmann et
al.~\cite{heinzmann2026acceleration}, which reports speed-ups of {up to four} orders of
magnitude. Such schemes reduce the number of cycles that are explicitly resolved{. The cost of each resolved cycle depends instead on the mesh required by the regularization.
A different route avoids the cycle-by-cycle solution altogether: a crack-growth law is prescribed and
integrated with the compliance of a single monotonic phase-field analysis~\cite{Castillon2025}.}

This work pursues the complementary, \emph{spatial} route{, which remains
compatible with cycle jumping and exploits the coarser mesh that the fourth-order
regularization admits at the same accuracy. The question addressed is
{threefold:} (i) whether a fourth-order model on a much coarser mesh predicts the same fatigue life as a
second-order model on the fine mesh that the latter requires, (ii) how much cost per cycle the coarser
mesh {saves, and (iii) whether this saving persists when the number of resolved cycles is reduced by an
adaptive cycle-jump scheme~\cite{heinzmann2026acceleration}.}}
A {higher-order} isogeometric phase-field model of brittle fracture (AT1 and AT2){~\cite{Greco2024,Greco2025} is extended} to fatigue through the asymptotic
toughness-degradation framework~\cite{Carrara2020}, with the crack-irreversibility
constraint enforced in a parameter-free manner as a symmetric linear complementarity
problem solved with {projected successive over-relaxation (PSOR)}~\cite{Marengo2021}. {The two orders are compared (i) in terms of cycles to failure on a single-edge-notched
specimen, for both the AT1 and the AT2 functionals over almost two {orders of magnitude} of life, and (ii) in terms
of lives and crack-growth rates on a standard compact-tension specimen under force control, analyzed by the finite cell method. The degrees of freedom and the measured wall-clock time per cycle are reported on the mesh
adopted for each {order. Finally, both orders are combined with the adaptive cycle-jump scheme
of~\cite{heinzmann2026acceleration} on both specimens.}}

The remainder of the paper is organized as follows. Sec.~\ref{sec:methods}
presents the {higher-order} phase-field formulation and its fatigue extension{,
Sec.}~\ref{sec:discretization} details the isogeometric discretization{, including the
finite cell method used for the compact-tension specimen,} and the
staggered PSOR solution scheme{, Sec.}~\ref{sec:numerical} reports the numerical
results{{} and
Sec.}~\ref{sec:conclusions} draws the conclusions and outlines directions for
future work{; the appendices collect the complete results and the details of the post-processing}.

\FloatBarrier
\providecommand{\dd}{\mathrm{d}}
\providecommand{\abar}{\bar{\alpha}}
\providecommand{\aT}{\alpha_{T}}
\providecommand{\eps}{\bm{\upvarepsilon}}
\providecommand{\pop}{\psi_{0}^{+}}
\providecommand{\pom}{\psi_{0}^{-}}

\section{Variational phase-field formulation of fatigue fracture}\label{sec:methods}

The evolution of a brittle crack is described here through the phase-field
technique, following the higher-order isogeometric formulations of Greco et
al.~\cite{Greco2024,Greco2025} for the quasi-static case, here extended to
cyclic loading by means of the fatigue framework of Carrara et
al.~\cite{Carrara2020}. Throughout, two-dimensional problems under plane-strain
conditions are considered, and both the second- and the fourth-order regularizations
are presented in a unified way, as well as
both the AT1 and AT2 families of dissipation functionals.

\subsection{Kinematics and admissible fields}\label{ssec:kinematics}

Let $\Omega\subset\mathbb{R}^{2}$ be the reference configuration, an open,
bounded domain whose boundary $\partial\Omega$ is split into a Dirichlet part
$\partial\Omega_{D}$ and a Neumann part $\partial\Omega_{N}$, with
$\partial\Omega_{D}\cup\partial\Omega_{N}=\partial\Omega$ and
$\partial\Omega_{D}\cap\partial\Omega_{N}=\emptyset$. Small strains are assumed,
i.e., $\eps=\nabla^{s}\bm u$, where $\nabla^{s}$ denotes the symmetric part of the
gradient. Given a prescribed boundary displacement $\bar{\bm u}$, the admissible
displacements belong to
\begin{equation}
  \mathcal{U}_{\bm u}
  :=\bigl\{\bm u\in H^{1}(\Omega;\mathbb{R}^{2})\;:\;\bm u=\bar{\bm u}
  \ \text{on}\ \partial\Omega_{D}\bigr\}.
  \label{eq:space-u}
\end{equation}
{The phase-field $d$ is a smooth regularization of the sharp crack, with $d=0$
denoting the intact material and $d=1$ the fully broken state.} The regularity required for $d$ depends on the order of the formulation,
so that
\begin{equation}
  \mathcal{U}_{d}^{ii}:=\bigl\{d\in H^{1}(\Omega)\;:\;d\ge0\bigr\},
  \qquad
  \mathcal{U}_{d}^{iv}:=\bigl\{d\in H^{2}(\Omega)\;:\;d\ge0\bigr\},
  \label{eq:space-d}
\end{equation}
respectively for the second- and fourth-order formulations{. The functional setting of the
fourth-order problem is discussed in~\cite{Greco2025}}. Here and in the
sequel the superscripts $ii$ and $iv$ label second- and fourth-order quantities{. In the discrete operators of
{Sec.}~\ref{ssec:slcp}, whose superscripts already denote the staggered iteration and the model family, they
are written as subscripts}.

\subsection{Regularized energy functional}\label{ssec:energy}

For a fixed loading configuration the total energy of the body reads
\begin{equation}
  \Pi^{ii,iv}(\bm u,d)
  =\mathcal{E}(\bm u,d)
  +\mathcal{D}^{ii,iv}(d)
  -\mathcal{W}^{\mathrm{ext}}(\bm u),
  \label{eq:total-energy}
\end{equation}
where $\mathcal{E}$ is the (degraded) elastic strain energy, $\mathcal{D}^{ii,iv}$
is the regularized fracture energy, and
$\mathcal{W}^{\mathrm{ext}}(\bm u)=\int_{\Omega}\bm b\cdot\bm u\,\dd\Omega
+\int_{\partial\Omega_{N}}\bm t\cdot\bm u\,\dd\Gamma$ is the work of the body
forces $\bm b$ and tractions $\bm t$.

To prevent crack growth and interpenetration in compression, only the tensile
part of the strain energy is degraded. Adopting the volumetric-deviatoric split
of Amor et al.~\cite{Amor2009}, the elastic energy is
\begin{equation}
  \mathcal{E}(\bm u,d)
  =\int_{\Omega}\Bigl[\,g(d)\,\pop(\eps)+\pom(\eps)\,\Bigr]\dd\Omega,
  \label{eq:elastic-energy}
\end{equation}
with active (tensile) and inactive (compressive) densities
\begin{equation}
  \pop(\eps):=\tfrac12 K\,\langle\operatorname{tr}\eps\rangle_{+}^{2}
  +\mu\,\eps_{\mathrm{dev}}\!:\!\eps_{\mathrm{dev}},
  \qquad
  \pom(\eps):=\tfrac12 K\,\langle\operatorname{tr}\eps\rangle_{-}^{2},
  \label{eq:amor-split}
\end{equation}
where $K$ and $\mu$ are the bulk and shear moduli,
$\eps_{\mathrm{dev}}=\eps-\tfrac13(\operatorname{tr}\eps)\,\bm I$ is the deviatoric
strain (the three-dimensional deviator is retained under plane strain, as
in~\cite{Greco2024}), and $\langle x\rangle_{\pm}=\tfrac12(x\pm|x|)$ are the
positive and negative parts. The stiffness degradation is governed by the quadratic function
\begin{equation}
  g(d)=(1-d)^{2}{.}
  \label{eq:degradation}
\end{equation}
Only $\pop$ is multiplied by
$g(d)$, so that the material response is degraded in tension while remaining
intact in compression.

{The fracture energy of the second- and fourth-order models reads:
\begin{equation}
  \mathcal{D}^{ii}(d)
  =\int_{\Omega}\frac{G_{c}}{c_{w}}\,\gamma_{\ell}^{ii}(d,\nabla d)\,\dd\Omega,
  \qquad
  \mathcal{D}^{iv}(d)
  =\int_{\Omega}\frac{G_{c}}{c_{w}}\,\gamma_{\ell}^{iv}(d,\nabla d,\Delta d)\,\dd\Omega,
  \label{eq:fracture-energy}
\end{equation}}%
where $G_{c}>0$ is the material toughness (fracture energy per unit area),
{$\ell_{0}>0$ is the internal length, small compared with the
characteristic dimensions of the domain,} and $c_{w}$ is the
normalization constant that guarantees the correct energy $G_{c}$ in the
$\Gamma$-limit $\ell_{0}\to0$~{\cite{Negri2020,Greco2024,Greco2025}}. The crack surface
density is:
\begin{equation}
  \gamma_{\ell}^{ii}=\frac{w(d)}{\ell_{0}}+a_{1}\,\ell_{0}\,|\nabla d|^{2},
  \qquad
  \gamma_{\ell}^{iv}=\frac{w(d)}{\ell_{0}}+a_{1}\,\ell_{0}\,|\nabla d|^{2}
  +a_{2}\,\ell_{0}^{3}\,(\Delta d)^{2},
  \label{eq:crack-density}
\end{equation}
where $\Delta(\cdot)$ denotes the Laplacian. {The local dissipation $w(d)$ selects the model family: $w(d)=d^{2}$ gives the AT2 model and $w(d)=d$ the AT1 model (Table~\ref{tab:constants}), whose distinctive features, namely the elastic threshold and the compact support of the optimal profile, are discussed in~\cite{PhamAmor2011,Greco2024,Greco2025}.} {The
coefficients $a_{1}$ and $a_{2}$ are model choices, and $c_{w}$ follows from} the $\Gamma$-convergence analysis of the corresponding optimal
crack profile~\cite{Greco2024,Greco2025}.
The term
$a_{2}\,\ell_{0}^{3}\,(\Delta d)^{2}$ is the distinctive feature of the
fourth-order regularization{. It} involves the Laplacian of the phase-field and
therefore requires $C^{1}$-continuous approximations, a condition naturally met
within single-patch isogeometric analysis at least with quadratic basis functions.

\begin{table}[t]
  \centering
  \caption{Model constants in the crack surface density {\cite{Borden2014,Greco2024,Greco2025}}.}
  \label{tab:constants}
  \begin{tabular}{@{}llccc@{}}
    \toprule
    Model & $w(d)$ & $c_{w}$ & $a_{1}$ & $a_{2}$ \\
    \midrule
    AT2, second order & $d^{2}$ & $2$ & $1$ & $0$ \\
    AT2, fourth order & $d^{2}$ & $2$ & $1/2$ & $1/16$ \\
    AT1, second order & $d$ & $8/3$ & $1$ & $0$ \\
    AT1, fourth order & $d$ & $4.4485$ & $1$ & $1$ \\
    \bottomrule
  \end{tabular}
\end{table}

The one-dimensional optimal profiles associated with Eq.~\eqref{eq:crack-density} set
the resolution requirements of the discretization. For the AT2 models the
profile decays exponentially and is supported on the whole real line. {For the AT1 models,
instead, the optimal profile has compact support, of half-width $2\ell_{0}$ at second
order~\cite{PhamAmor2011} and $R_{*}\ell_{0}$ at fourth order, where $R_{*}$ is the
dimensionless support computed in~\cite{Greco2025}, $R_{*}=3.83$ for $a_{2}=1$
(Table~\ref{tab:constants}). {With this parameter choice, at} the same $\ell_{0}$ the fourth-order profile is thus almost
twice as {wide}{. Moreover}{,} it is continuously differentiable, whereas the second-order profile has a
corner at the crack center.}

{The normalization constant $c_{w}$ also sets the homogeneous response of the regularized
model. In a homogeneous state the gradient terms of Eq.~\eqref{eq:crack-density} vanish, and for
the AT1 models damage starts when $\pop$ reaches the energy threshold
$\psi_{c}=G_{c}/(2\,c_{w}\,\ell_{0})$~\cite{PhamAmor2011,Tanne2018}. The two AT2 models share $c_{w}=2$
and hence the same homogeneous response at equal $\ell_{0}$, whereas the two AT1 models do not
(Table~\ref{tab:constants}).}

\subsection{Fatigue extension}\label{ssec:fatigue}
Under cyclic loading, the fracture toughness is progressively degraded by the
accumulated mechanical history, following Carrara et al.~\cite{Carrara2020}. The
coupling is introduced by replacing the toughness in the fracture energy
in Eq.~\eqref{eq:fracture-energy} by an effective, history-dependent toughness,
\begin{equation}
  G_{c}\ \longrightarrow\ f(\abar)\,G_{c},
  \label{eq:Gc-degradation}
\end{equation}
where $f(\abar)\in(0,1]$ is a monotonically decreasing fatigue degradation
function of the cumulated history variable $\abar$. The driving quantity of the
accumulation is the \emph{degraded} active energy density at a material point~\cite{Carrara2020},
\begin{equation}
  \alpha:=g(d)\,\pop(\eps).
  \label{eq:alpha}
\end{equation}
The cumulated history variable increases only during loading,
\begin{equation}
  \abar(t)=\int_{0}^{t}\langle\dot{\alpha}\rangle_{+}\,\dd\tau,
  \label{eq:alphabar}
\end{equation}
{with $\langle\cdot\rangle_{+}$ the positive part,} so that $\abar$ is monotonically non-decreasing in time.
{The asymptotic} degradation function~\cite{Carrara2020} is adopted,
\begin{equation}
  f(\abar)=
  \begin{cases}
    1, & \abar\le\aT,\\[2mm]
    \left(\dfrac{2\,\aT}{\abar+\aT}\right)^{2}, & \abar>\aT,
  \end{cases}
  \label{eq:fatigue-fun}
\end{equation}
where $\aT$ is the fatigue threshold, a {model} parameter marking the energy
level at which toughness degradation begins{. It is not a tabulated material constant, and
it can either be calibrated on W\"ohler and crack-growth data~\cite{heinzmann2026acceleration} or be tied to the energy
scale $G_{c}/\ell_{0}$ of the regularized model~\cite{Carrara2020}}. With Eq.~\eqref{eq:Gc-degradation}, the
total energy in Eq.~\eqref{eq:total-energy} becomes
\begin{equation}
  \Pi^{ii,iv}(\bm u,d)
  =\int_{\Omega}\Bigl[\,g(d)\,\pop(\eps)+\pom(\eps)\,\Bigr]\dd\Omega
  +\int_{\Omega} f(\abar)\,\frac{G_{c}}{c_{w}}\,\gamma_{\ell}^{ii,iv}\,\dd\Omega
  -\mathcal{W}^{\mathrm{ext}}(\bm u).
  \label{eq:total-energy-fatigue}
\end{equation}
Since $\abar$ is monotone increasing and $f$ monotone decreasing, the effective
toughness is itself irreversibly consumed. {As $f$ vanishes asymptotically},
the model has no intrinsic endurance limit: any load amplitude that produces
$\pop>0$ eventually {lowers $f$ enough for the crack to propagate and} fails the specimen in a finite number
of cycles~\cite{Carrara2020}.

\subsection{Quasi-static evolution}\label{ssec:kkt}

The quasi-static evolution $t\mapsto(\bm u(t),d(t))$ is governed, at each instant{{} and for a
given fatigue history $\abar$},
by the minimization of the energy in Eq.~\eqref{eq:total-energy-fatigue} subject to the
irreversibility of the phase-field, $\dot d\ge0$. {Enforcing the power identity{{} (energy conservation~\cite{Greco2024})}, the configuration $(\bm u,d)$ is in
equilibrium when it satisfies, for every admissible variation $\delta\bm u$, with $\delta\bm u=\bm 0$ on $\partial\Omega_{D}$, and $\delta d\ge0$,}
the Karush-Kuhn-Tucker (KKT) conditions
\begin{equation}
  \begin{cases}
    \partial_{\bm u}\Pi^{ii,iv}(\bm u,d)[\delta\bm u]=0,\\[1mm]
    \partial_{d}\Pi^{ii,iv}(\bm u,d)[\delta d]\ge0,\\[1mm]
    \partial_{d}\Pi^{ii,iv}(\bm u,d)[\dot d]=0,
    \qquad \dot d\ge0,
  \end{cases}
  \label{eq:kkt}
\end{equation}
where the first equation is the mechanical equilibrium, the second inequality is the damage criterion, and the third {condition} is the complementarity (consistency) condition and the irreversibility constraint $\dot d\ge0$, from which the symmetric linear complementarity problem is obtained ({Sec.}~\ref{ssec:slcp}).

Localizing the variational conditions yields the strong form. Taking the variation
of Eq.~\eqref{eq:total-energy-fatigue} with respect to $\bm u$
recovers the mechanical balance
\begin{equation}
  \nabla\!\cdot\!\bm\sigma+\bm b=\bm 0 \ \ \text{in}\ \Omega,
  \qquad \bm u=\bar{\bm u}\ \ \text{on}\ \partial\Omega_{D},
  \qquad \bm\sigma\cdot\bm n=\bm t\ \ \text{on}\ \partial\Omega_{N},
  \label{eq:equilibrium}
\end{equation}
where{, with $\psi(\eps,d)=g(d)\,\pop(\eps)+\pom(\eps)$,} the phase-field stress follows
from Eqs.~\eqref{eq:elastic-energy}-\eqref{eq:degradation},
\begin{equation}
  \bm\sigma:=\partial_{\eps}\psi(\eps,d)
  =g(d)\,\partial_{\eps}\pop(\eps)+\partial_{\eps}\pom(\eps)
  =\bm\sigma^{+}+\bm\sigma^{-}.
  \label{eq:stress}
\end{equation}
The variation with respect to $d$ yields the phase-field governing inequality,
which for the fatigue model reads{, for every admissible $\delta d\ge0$,}
{\begin{equation}
\begin{split}
  \partial_{d}\Pi^{ii}[\delta d]
  ={}&\int_{\Omega}-2(1-d)\,\pop\,\delta d\,\dd\Omega \\
  &+\int_{\Omega} f(\abar)\,\frac{G_{c}}{c_{w}}
  \Bigl(\tfrac{w'(d)}{\ell_{0}}\,\delta d
  +2a_{1}\ell_{0}\,\nabla d\!\cdot\!\nabla\delta d\Bigr)\dd\Omega\ \ge 0,\\[2mm]
  \partial_{d}\Pi^{iv}[\delta d]
  ={}&\int_{\Omega}-2(1-d)\,\pop\,\delta d\,\dd\Omega \\
  &+\int_{\Omega} f(\abar)\,\frac{G_{c}}{c_{w}}
  \Bigl(\tfrac{w'(d)}{\ell_{0}}\,\delta d
  +2a_{1}\ell_{0}\,\nabla d\!\cdot\!\nabla\delta d\\
  &\qquad+2a_{2}\ell_{0}^{3}\,\Delta d\, \Delta\delta d\Bigr)\dd\Omega\ \ge 0.
\end{split}
\label{eq:pf-weak}
\end{equation}}%
Integrating by parts{, as for Eq.~\eqref{eq:equilibrium}, gives the strong form
\begin{equation}
\begin{split}
  &-2(1-d)\,\pop+\frac{G_{c}}{c_{w}}\Bigl[f(\abar)\,\frac{w'(d)}{\ell_{0}}
  -2a_{1}\ell_{0}\,\nabla\!\cdot\!\bigl(f(\abar)\,\nabla d\bigr)\\
  &\qquad+2a_{2}\ell_{0}^{3}\,\Delta\bigl(f(\abar)\,\Delta d\bigr)\Bigr]\ge0
  \quad\text{in}\ \Omega,
\end{split}
  \label{eq:pf-strong}
\end{equation}
with $a_{2}=0$ for the second-order model, together with $\dot d\ge0$ and the complementarity
condition of Eq.~\eqref{eq:kkt}. Where $d$ is not prescribed, the boundary conditions are the natural
ones, $\nabla d\cdot\bm n=0$ for the second-order model and $\Delta d=0$,
$a_{1}f(\abar)\,\nabla d\cdot\bm n-a_{2}\ell_{0}^{2}\,\nabla\bigl(f(\abar)\Delta d\bigr)\cdot\bm n=0$ for the
fourth-order one. Eq.~\eqref{eq:pf-strong} is} a fourth-order (bi-Laplacian) partial differential
inequality in $d$ for the fourth-order model, and a second-order one for the
second-order model{. The} fatigue weight $f(\abar)$ multiplies the whole
{dissipative contribution. This weighting} is the only modification introduced by the
cyclic model with respect to the static case~\cite{Greco2024,Carrara2020}.

\FloatBarrier
\providecommand{\dd}{\mathrm{d}}
\providecommand{\abar}{\bar{\alpha}}
\providecommand{\aT}{\alpha_{T}}
\providecommand{\eps}{\bm{\upvarepsilon}}
\providecommand{\pop}{\psi_{0}^{+}}
\providecommand{\pom}{\psi_{0}^{-}}
\providecommand{\ii}{i}
\providecommand{\jj}{j}
\providecommand{\pp}{p}

\section{Isogeometric discretization and staggered solution scheme}\label{sec:discretization}

Due to the irreversibility of fracture, the evolution problem of
{Sec.}~\ref{sec:methods} is path dependent, and its solution requires a time
integration of the mechanical model that enforces $\dot d\ge0$. Each load step is
solved by an alternate-minimization (staggered) scheme. Once discretized in space by an isogeometric Galerkin method {\cite{Greco2024}}, the phase-field problem is recast as a symmetric linear complementarity problem and solved by projected successive over-relaxation.

\subsection{Load stepping and incremental problem}\label{ssec:time}

The loading history is partitioned into steps $t_{0}<t_{1}<\dots<t_{N}$. Given the
converged state $(\bm u_{n-1},d_{n-1})$ at $t_{n-1}$, the state $(\bm u_{n},d_{n})$
at $t_{n}$ is the solution of the time-discrete counterpart of the KKT system in
Eq.~\eqref{eq:kkt},
\begin{equation}
  \begin{cases}
    \partial_{\bm u}\Pi^{ii,iv}(\bm u_{n},d_{n})=\bm 0,\\[1mm]
    \partial_{d}\Pi^{ii,iv}(\bm u_{n},d_{n})[\delta d]\ge0,\\[1mm]
    \partial_{d}\Pi^{ii,iv}(\bm u_{n},d_{n})[d_{n}-d_{n-1}]=0,
    \qquad d_{n}\ge d_{n-1},
  \end{cases}
  \label{eq:time-kkt}
\end{equation}
where irreversibility is enforced through the discrete monotonicity
$d_{n}\ge d_{n-1}$. Introducing the phase-field increment
$\Delta d_{n}:=d_{n}-d_{n-1}\ge0$ as the unknown, the phase-field relations
in Eq.~\eqref{eq:time-kkt} take the form of the variational inequality
\begin{equation}
\begin{gathered}
  \partial_{d}\Pi^{ii,iv}(\bm u_{n},d_{n-1}+\Delta d_{n})[\delta d]\ge0, \\
  \partial_{d}\Pi^{ii,iv}(\bm u_{n},d_{n-1}+\Delta d_{n})[\Delta d_{n}]=0,
  \qquad \Delta d_{n}\ge0,
\end{gathered}
  \label{eq:var-ineq}
\end{equation}
which, by the linearity of $\partial_{d}\Pi^{ii,iv}$ with respect to $\Delta d_{n}$,
becomes the linear complementarity problem discretized below. For the fatigue
model, the effective toughness $f(\abar)G_{c}$ is held fixed within the step and
updated once per converged step from the accumulated history in
Eq.~\eqref{eq:alphabar}, as detailed in {Sec.}~\ref{ssec:fatigue-algo}.

Each load step is therefore solved by alternate minimization: at the staggered
iteration {$k$} the energy is minimized with respect to the displacement at fixed
phase-field and then with respect to the phase-field at fixed displacement,
{\begin{equation}
\begin{gathered}
  \bm u^{k}\in\arg\min\bigl\{\Pi^{ii,iv}(\bm u,d^{k-1})\;:\;\bm u\in\mathcal{U}_{\bm u}\bigr\}, \\
  d^{k}\in\arg\min\bigl\{\Pi^{ii,iv}(\bm u^{k},d)\;:\;d\in\mathcal{U}_{d}^{ii,iv},\ d\ge d_{n-1}\bigr\},
\end{gathered}
  \label{eq:staggered}
\end{equation}}%
iterating until convergence of the out-of-balance residual.

\subsection{Isogeometric spatial discretization}\label{ssec:iga}

A Galerkin isogeometric discretization~\cite{HUGHES20054135,cottrell2009isogeometric}
is adopted, with quadratic, $C^{1}$-continuous B-splines or NURBS, used identically for the
second- and the fourth-order formulations so that the comparison between orders is
not biased by the choice of basis{. Quadratic is the lowest degree that delivers this
continuity, and higher degrees are not considered}. The $C^{1}$-continuity, obtained by
$k$-refinement and impractical with $C^{0}$-Lagrangian finite elements, is exactly
what the fourth-order weak form in Eq.~\eqref{eq:pf-weak} demands through the
Laplacian of the phase-field. Denoting by $R_{\ii,\pp}$ the bivariate NURBS basis
(multi-index $\ii$, degrees $\pp$), the displacement and phase-field variables and
their variations are approximated as
{\begin{equation}
\begin{gathered}
  \bm u\approx\bm u_{h}=\sum_{\ii}R_{\ii,\pp}\,\hat{\bm u}_{\ii},
  \quad
  \delta\bm u\approx\sum_{\ii}R_{\ii,\pp}\,\delta\hat{\bm u}_{\ii}, \\
  d\approx d_{h}=\sum_{\ii}R_{\ii,\pp}\,\hat d_{\ii},
  \quad
  \delta d\approx\sum_{\ii}R_{\ii,\pp}\,\delta\hat d_{\ii},
\end{gathered}
  \label{eq:fields}
\end{equation}}%
where $\hat{\bm u}_{\ii}$ and $\hat d_{\ii}$ are the {degrees of freedom (control variables)}, {and the same scalar basis
$R_{\ii,\pp}$ is used for both displacement components and for the phase-field.} The discrete first- and second-derivative operators
of the phase-field, needed for the gradient and Laplacian terms of the crack
surface density in Eq.~\eqref{eq:crack-density}, are
{\begin{equation}
\begin{gathered}
  \nabla d_{h}=\sum_{\ii}\bm B_{\ii,\pp}\,\hat d_{\ii},
  \quad
  \Delta d_{h}=\sum_{\ii}C_{\ii,\pp}\,\hat d_{\ii}, \\
  \bm B_{\ii,\pp}=
  \begin{bmatrix}\partial R_{\ii,\pp}/\partial x_{1}\\[0.6mm]\partial R_{\ii,\pp}/\partial x_{2}\end{bmatrix},
  \quad
  C_{\ii,\pp}=
  \partial^{2}R_{\ii,\pp}/\partial x_{1}^{2}+\partial^{2}R_{\ii,\pp}/\partial x_{2}^{2}.
\end{gathered}
  \label{eq:BdCd}
\end{equation}}%
The operator $C_{\ii,\pp}$, the Laplacian of the basis functions, is well defined
thanks to the $C^{1}$ continuity of the spline space and is the discrete
counterpart of the fourth-order term.

\subsection{{Immersed geometries: finite cell method}}\label{ssec:fcm}

{The compact-tension specimen of {Sec.}~\ref{sec:setups}, with its pin holes and notch, is
embedded in a single patch by the finite cell method (FCM)~{\cite{Parvizian2007, Schillinger2015, Hug2020}},
in its isogeometric form~\cite{Rank2012,Schillinger2012,Marussig2018}. The physical domain $\Omega$,
described by a level set, is immersed in a rectangle $\Omega_{\square}\supset\Omega$ covered by the
B-spline patch, and every integral of {Secs.}~{\ref{ssec:iga}} {to}~\ref{ssec:fatigue-algo} is extended to
$\Omega_{\square}$ with the {indicator function $\chi$}
\begin{equation}
  \int_{\Omega}(\cdot)\,\dd\Omega\;\to\;\int_{\Omega_{\square}}\chi\,(\cdot)\,\dd\Omega,
  \qquad
  \chi=\begin{cases}1&\text{in }\Omega,\\ 10^{-8}&\text{in }\Omega_{\square}\setminus\Omega,\end{cases}
  \label{eq:fcm}
\end{equation}
for both the elastic and the fracture {terms}{. The} small value in the fictitious domain {keeps} the
discrete problems well posed~\cite{Parvizian2007}. The elements cut by the boundary are integrated by a
quadtree subdivision of depth three restricted to their physical part~\cite{Duster2008,Schillinger2015},
and the B-splines whose support does not intersect $\Omega$ are removed, their phase-field being fixed
to zero. The spline space is unchanged, and with it the $C^{1}$-continuity and the operators of
Eq.~\eqref{eq:BdCd}. {Dirichlet} conditions on immersed boundaries are imposed
weakly~{\cite{Ruess2013}{, by a penalty term detailed for the pins of the C(T) specimen in Sec.~\ref{sec:setups}}.}}

\subsection{Symmetric linear complementarity problem}\label{ssec:slcp}

The constrained phase-field problem in Eq.~\eqref{eq:var-ineq} is now discretized.
Testing with the discrete variations in Eq.~\eqref{eq:fields} and using the
linearity in the increment, the vector of phase-field control increments
{$\Delta\hat{\mathbf d}^{k}$ at the staggered iteration $k$ satisfies}
{\begin{equation}
  \bigl[\Delta\hat{\mathbf d}^{k}\bigr]^{\!\top}
  \partial_{d}\Pi^{ii,iv}\!\bigl(\hat{\bm u}^{k},\hat{\mathbf d}_{n-1}+\Delta\hat{\mathbf d}^{k}\bigr)
  =\bigl(\Delta\hat{\mathbf d}^{k}\bigr)^{\!\top}
  \Bigl[\,\bm Q^{k}_{ii,iv}\,\Delta\hat{\mathbf d}^{k}+\tilde{\bm q}^{\,k}_{ii,iv}\Bigr],
  \label{eq:slcp-quad}
\end{equation}}%
where the constitutive matrix and the constant vector are
{\begin{equation}
  \bm Q^{k}_{ii,iv}:=\bm\Psi(\hat{\bm u}^{k})+f(\abar)\,G_{c}\,\bm\Phi_{ii,iv},
  \quad
  \tilde{\bm q}^{\,k}_{ii,iv}:=\bm Q^{k}_{ii,iv}\,\hat{\mathbf d}_{n-1}
  -\bm\psi(\hat{\bm u}^{k})+f(\abar)\,G_{c}\,\bm\phi_{ii,iv},
  \label{eq:Qq}
\end{equation}}%
with the fatigue weight $f(\abar)$ multiplying the fracture (dissipation)
operators{{} Gauss point by Gauss point{, as detailed in Sec.~\ref{ssec:fatigue-algo}}}, and $\bm\phi_{ii,iv}$ a constant vector present only for the AT1
family and vanishing for AT2. The free-energy matrix $\bm\Psi$ and vector
$\bm\psi$ stem from the discretization of the active elastic energy density $\pop$,
obtained from the volumetric-deviatoric split as in~\cite{Greco2024},
{\begin{equation}
  \bigl(\bm\Psi(\hat{\bm u}^{k})\bigr)_{\ii\jj}=\int_{\Omega}2\,\pop(\hat{\bm u}^{k})\,R_{\ii}R_{\jj}\,\dd\Omega,
  \qquad
  \bigl(\bm\psi(\hat{\bm u}^{k})\bigr)_{\ii}=\int_{\Omega}2\,\pop(\hat{\bm u}^{k})\,R_{\ii}\,\dd\Omega.
  \label{eq:Psi}
\end{equation}}%
{The dissipation matrix $\bm\Phi_{ii,iv}$ and vector $\bm\phi_{ii,iv}$ follow from the crack
surface density in Eq.~\eqref{eq:crack-density} with the constants of
Table~\ref{tab:constants}. For the AT2 family the quadratic local dissipation
$w(d)=d^{2}$ contributes to the matrix and no constant vector arises
($\bm\phi^{\mathrm{AT2}}_{ii,iv}=\bm 0$),
\begin{equation}
\begin{gathered}
  \bigl(\bm\Phi^{\mathrm{AT2}}_{ii}\bigr)_{\ii\jj}=\int_{\Omega}\Bigl(\ell_{0}^{-1}R_{\ii}R_{\jj}
  +\ell_{0}\,\bm B_{\ii,\pp}\!\cdot\!\bm B_{\jj,\pp}\Bigr)\dd\Omega, \\
  \bigl(\bm\Phi^{\mathrm{AT2}}_{iv}\bigr)_{\ii\jj}=\int_{\Omega}\Bigl(\ell_{0}^{-1}R_{\ii}R_{\jj}
  +\tfrac{\ell_{0}}{2}\,\bm B_{\ii,\pp}\!\cdot\!\bm B_{\jj,\pp}
  +\tfrac{\ell_{0}^{3}}{16}\,C_{\ii,\pp}C_{\jj,\pp}\Bigr)\dd\Omega,
\end{gathered}
  \label{eq:Phi}
\end{equation}
whereas for the AT1 family the linear local dissipation $w(d)=d$ does not
contribute to the matrix but produces the constant vector $\bm\phi$ of
Eq.~\eqref{eq:Qq},
\begin{equation}
\begin{gathered}
  \bigl(\bm\Phi^{\mathrm{AT1}}_{ii}\bigr)_{\ii\jj}
  =\frac{2}{c_{w}}\int_{\Omega}\ell_{0}\,\bm B_{\ii,\pp}\!\cdot\!\bm B_{\jj,\pp}\,\dd\Omega,
  \qquad
  \bigl(\bm\phi^{\mathrm{AT1}}_{ii,iv}\bigr)_{\ii}
  =\frac{1}{c_{w}}\int_{\Omega}\frac{R_{\ii}}{\ell_{0}}\,\dd\Omega, \\
  \bigl(\bm\Phi^{\mathrm{AT1}}_{iv}\bigr)_{\ii\jj}
  =\frac{2}{c_{w}}\int_{\Omega}\Bigl(\ell_{0}\,\bm B_{\ii,\pp}\!\cdot\!\bm B_{\jj,\pp}
  +\ell_{0}^{3}\,C_{\ii,\pp}C_{\jj,\pp}\Bigr)\dd\Omega.
\end{gathered}
  \label{eq:Phi-at1}
\end{equation}}%
Regardless of the model and order, the rigorous solution of the constrained
phase-field problem is equivalent to the \emph{symmetric linear complementarity
problem} (SLCP) \cite{Marengo2021}
{\begin{equation}
  \begin{cases}
    \bigl(\Delta\hat{\mathbf d}^{k}\bigr)^{\!\top}\bigl(\bm Q^{k}_{ii,iv}\,\Delta\hat{\mathbf d}^{k}+\tilde{\bm q}^{\,k}_{ii,iv}\bigr)=0,\\[1mm]
    \bm Q^{k}_{ii,iv}\,\Delta\hat{\mathbf d}^{k}+\tilde{\bm q}^{\,k}_{ii,iv}\ge\bm 0,
    \qquad \Delta\hat{\mathbf d}^{k}\ge\bm 0,
  \end{cases}
  \label{eq:slcp}
\end{equation}}%
whose complementarity condition is the discrete phase-field activation, the first
inequality delimits the linear elastic (undamaged) region, and the second enforces
irreversibility~\cite{Greco2024,Marengo2021}.
The SLCP is solved, without any
parameter to calibrate in contrast with penalty methods~\cite{Gerasimov2019},
by the projected successive over-relaxation (PSOR) algorithm~\cite{Marengo2021,MangasarianJOTA1977}{,
used here with at most $300$ {iterations} and stopping tolerances of at most $10^{-4}$ on the
maximum change of the increment and $10^{-9}$ on the activation residuals}.

\subsection{Cyclic fatigue solver}\label{ssec:fatigue-algo}

\begin{algorithm}[!t]
  \SetAlgoLined\DontPrintSemicolon
  \caption{Cyclic staggered IGA phase-field fatigue solver}
  \label{alg:fatigue}
  \KwIn{{load} amplitude $u_{\max}$ {($P_{\max}$ in force control)}, load ratio $R=u_{\min}/u_{\max}$, cycles $N_{\mathrm{cyc}}$, steps per cycle $n_{s}$, {total load steps $N_{\mathrm{step}}=N_{\mathrm{cyc}}\,n_{s}$, initial phase-field $d_{0}$ (IPF notch)}, threshold $\aT$, tolerance $\mathrm{TOL}_{F}$}
  \KwOut{crack length, peak reaction and $\max\abar$ per cycle $\Rightarrow$ W\"ohler / Paris response}
  Precompute mesh, connectivity, element quantities and the Gauss-point operators {$(\bm\Phi_{\mathrm{gp}},\bm\phi_{\mathrm{gp}})$}{, on immersed geometries with the cut-cell quadrature and the weight $\chi$ of Eq.~\eqref{eq:fcm}}\;
  Initialize $d\leftarrow d_{0}$, $\abar\leftarrow 0$, $\alpha^{\mathrm{prev}}\leftarrow 0$\;
  Build the triangular cyclic history $u_{1},\dots,u_{N_{\mathrm{step}}}$ with $u_{\min}=R\,u_{\max}$\;
  \For{$n=1$ \KwTo $N_{\mathrm{step}}$}{
    $f_{\mathrm{gp}}\leftarrow f(\abar_{\mathrm{gp}})$ \tcp*{fatigue weight, Eq.~\eqref{eq:fatigue-fun}}
    {$\bigl(f(\abar)\bm\Phi,f(\abar)\bm\phi\bigr)\leftarrow\sum_{\mathrm{gp}}f_{\mathrm{gp}}\,(\bm\Phi_{\mathrm{gp}},\bm\phi_{\mathrm{gp}})$} \tcp*{$G_{c}\!\to\!f(\abar)G_{c}$, Eq.~\eqref{eq:FI-weight}}
    {apply the load $u_{n}$, on the Dirichlet {degrees of freedom} or, in force control, on the loaded pin};\quad {$k\leftarrow0$}\;
    \Repeat{{$R_{F}<\mathrm{TOL}_{F}$ or $k=k_{\max}$}}{
      $\hat{\mathbf U}\leftarrow$ \textsc{solveDisplacement}$(d)$ \tcp*{{equilibrium at frozen $d$, fixed-point iterations}}
      $\Delta\hat{\mathbf d}\leftarrow$ \textsc{solvePhaseField}{$(\hat{\mathbf U};f(\abar)\bm\Phi,f(\abar)\bm\phi)$} \tcp*{SLCP, Eq.~\eqref{eq:slcp}, via PSOR~\cite{Marengo2021}}
      {$\hat{\mathbf d}\leftarrow\hat{\mathbf d}_{n-1}+\Delta\hat{\mathbf d}$};\quad update residual {$R_{F}$};\quad {$k\leftarrow k+1$}\;
    }
    \ForEach{Gauss point}{
      $\alpha\leftarrow(1-d)^{2}\,\pop(\eps)$;\quad
      $\abar\leftarrow\abar+\langle\alpha-\alpha^{\mathrm{prev}}\rangle_{+}$;\quad
      $\alpha^{\mathrm{prev}}\leftarrow\alpha$ \tcp*{Eq.~\eqref{eq:alpha-update}}
    }
    \If{$u_{n}=u_{\max}$ \textnormal{(load peak)}}{
      record crack length $a$, peak reaction $R_{\mathrm{peak}}$ and $\max\abar$\;
    }
  }
\end{algorithm}

Following \cite{Carrara2020}, the fatigue analysis {is carried out with the same staggered solver as
the static one: the fatigue model enters only through the weighting of the fracture operators},
Gauss point by Gauss point, by the fatigue factor $f(\abar)$ of the accumulated history.
The
{dissipation operators of Eqs.~\eqref{eq:Phi}-\eqref{eq:Phi-at1} are precomputed once as sums of
Gauss-point (gp) contributions, $\bm\Phi=\sum_{\mathrm{gp}}\bm\Phi_{\mathrm{gp}}$ and
$\bm\phi=\sum_{\mathrm{gp}}\bm\phi_{\mathrm{gp}}$, and, at each load step, reassembled with the current
point-wise weight,
\begin{equation}
  f(\abar)\,\bm\Phi:=\sum_{\mathrm{gp}}f(\abar_{\mathrm{gp}})\,\bm\Phi_{\mathrm{gp}},
  \qquad
  f(\abar)\,\bm\phi:=\sum_{\mathrm{gp}}f(\abar_{\mathrm{gp}})\,\bm\phi_{\mathrm{gp}},
  \label{eq:FI-weight}
\end{equation}}%
so that $G_{c}\!\to\!f(\abar)G_{c}$ is realized locally. After each converged step
the history variable is updated at every Gauss point from the degraded driving
force in Eqs.~\eqref{eq:alpha}-\eqref{eq:alphabar},
{\begin{equation}
  \alpha_{\mathrm{gp}}=(1-d_{\mathrm{gp}})^{2}\,\pop(\eps_{\mathrm{gp}}),
  \qquad
  \abar_{\mathrm{gp}}\leftarrow\abar_{\mathrm{gp}}+\bigl\langle\alpha_{\mathrm{gp}}-\alpha_{\mathrm{gp}}^{\mathrm{prev}}\bigr\rangle_{+}.
  \label{eq:alpha-update}
\end{equation}}%
Since the staggered
scheme and the SLCP solver are untouched, the cost per cycle {is that of $n_{s}$ static
load steps, each requiring a number of staggered iterations that grows while the crack
propagates}, and the reduction in degrees of
freedom offered by the higher-order AT1 model transfers directly to the fatigue
simulation. The complete procedure, the staggered iteration embedded in the cyclic
loop, is summarized in Algorithm~\ref{alg:fatigue}{, which applies unchanged to immersed
geometries: the finite cell method of {Sec.}~\ref{ssec:fcm} enters only through the quadrature and
the operators computed before the cyclic loop, and through {the weak, penalty-based imposition of the Dirichlet conditions on the
immersed boundaries, which also applies the load (Sec.~\ref{sec:setups}). Homogeneous Neumann conditions on the
immersed boundaries need no special treatment}}.

{The number of resolved cycles can be reduced, independently of the order, by the adaptive cycle-jump
scheme of Heinzmann et al.~\cite{heinzmann2026acceleration}. After a block of resolved cycles, the history
variable $\abar$ is extrapolated at every Gauss point by a second-order expansion in the cycle number, over
a jump $\Delta N$ chosen so that a global control variable, the crack length once the fatigue threshold has
been reached, grows by a prescribed increment, here $\ell_{0}/2$. The cycle $N+\Delta N$ is then solved by
Algorithm~\ref{alg:fatigue} with the extrapolated history held fixed, and the jump is rejected and reduced if
this cycle does not converge or overshoots the increment. Displacement and phase-field are never
extrapolated, so that irreversibility remains enforced by the complementarity solver. The implementation
and its parameters are detailed in \ref{app:cj}.}

\FloatBarrier
\providecommand{\abar}{\bar{\alpha}}
\providecommand{\aT}{\alpha_{T}}

\section{Numerical tests}
\label{sec:numerical}

The proposed higher-order isogeometric phase-field fatigue model is assessed on two
benchmark geometries, a single-edge-notched tension specimen (SEN-T) and a {standard
compact-tension specimen, C(T), with the proportions of ASTM E647~\cite{ASTM_E647}}.
{Two} studies are carried out: the order and mesh
consistency of the AT2 {and AT1 models} on the former, {and the W\"ohler and Paris
responses of the fourth-order AT1 model, together with a comparison of the two orders in terms of
lives and crack-growth rates, on the latter.}
{On both specimens the analyses are also repeated with an adaptive cycle-jump scheme (Sec.~\ref{sec:cj}).}

Unless otherwise stated all tests share the same numerical ingredients. The analyses are carried out under plane-strain conditions, with quadratic $C^{1}$-continuous B-splines for both the displacement and the phase-field, so that the second- and the fourth-order regularizations share the same basis and can be compared directly, the mesh resolution, and hence the number of degrees of freedom, being varied with the order~\cite{Greco2024,Greco2025}.
Fatigue is introduced through the asymptotic toughness-degradation function $f(\abar)$ of Eq.~\eqref{eq:fatigue-fun}, with a {mean-load-independent} accumulation of the history variable $\abar$~\cite{Carrara2020}. {The fatigue threshold $\aT$~\cite{Carrara2020} is a parameter of the fatigue model: it is
kept fixed when the order of the regularization is changed, so that both orders share the same
material and fatigue parameters, and its value is reported for each test below.}
{All the analyses are run at load ratio $R=0$, with $16$ load steps per cycle (Table~\ref{tab:params}).}
{The phase-field is constrained to $d=0$ {close} to the {constraints (Table~\ref{tab:params}),} to preclude spurious nucleation {there.}}

\subsection{Test set-ups}
\label{sec:setups}

\begin{figure}[!ht]
\centering
\begin{subfigure}[b]{0.46\textwidth}\centering
  \includegraphics[height=5.0cm]{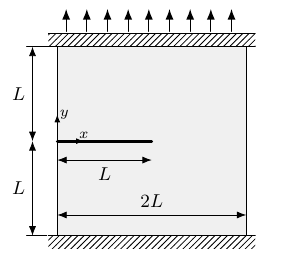}
  \caption{SEN-T}\label{fig:geom_sent}
\end{subfigure}\hfill
\begin{subfigure}[b]{0.50\textwidth}\centering
  \includegraphics[height=5.0cm]{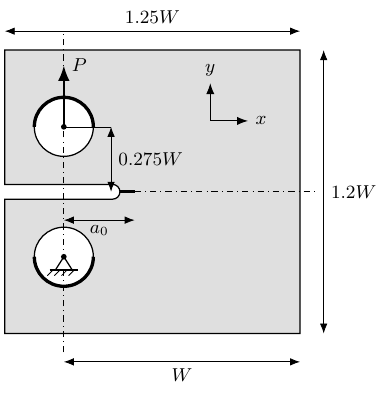}
  \caption{{C(T)}}\label{fig:geom_ct}
\end{subfigure}
\caption{Geometry {and boundary conditions} of the two benchmarks: (a) single-edge-notched
tension{, with the bottom edge clamped and a vertical displacement {$u_{y}=u_{\max}\mathcal{T}(t)$,
with $u_{x}=0$,} imposed on the top edge,} and (b) {{compact tension after ASTM E647,} with the pin holes and the notch embedded in {the
mesh,} the force {$P=P_{\max}\mathcal{T}(t)$} {applied on the upper pin} and the lower pin {fixed}}{. In both
cases $\mathcal{T}(t)$ is a triangular history between $0$ and $1$, i.e.\ load ratio $R=0$.}}
\label{fig:geometries}
\end{figure}

Geometry and boundary conditions of the two specimens are shown in Fig.~\ref{fig:geometries}. Both are seeded
with an initial crack modeled as a phase-field band through the interpolated pre-field (IPF)
technique{~\cite{Greco2024}} rather than as a geometric slit{{} (on the C(T) specimen, the
pre-crack ahead of the notch). The band is centered on the
crack line, with a half-width tied to the mesh size $h$}. 
Throughout this work the crack length {of the
crack-growth histories and rates} is measured {on the interpolated phase-field, as the position of
the crack tip, the farthest point of the crack band where $d\ge0.5$}. For complex crack patterns, an equivalent
image-based skeletonization can be used~\cite{Greco2024}.

\begin{table}[!ht]
\centering

\caption{Parameters of the two benchmarks. The meshes are uniform, with element size $h$.}
\label{tab:params}
\small
\begin{tabular}{@{}>{\raggedright\arraybackslash}p{0.22\textwidth}>{\raggedright\arraybackslash}p{0.34\textwidth}>{\raggedright\arraybackslash}p{0.36\textwidth}@{}}
\toprule
 & SEN-T & C(T) \\
\midrule
Geometry & square of side $2L=1\,\mathrm{mm}$ & \leavevmode{proportions of ASTM E647,} $W=1\,\mathrm{mm}$, thickness $B=1\,\mathrm{mm}$ \\
Initial crack & seeded on $y=0$, $x\in[0,L]$ & notch $0.0625\,\mathrm{mm}$ high ending at $a_{n}=0.2375\,\mathrm{mm}$, seeded pre-crack to $a_{0}=0.3\,\mathrm{mm}$ \\
\midrule
Material & \multicolumn{2}{>{\raggedright\arraybackslash}p{0.72\textwidth}}{$E=210\,\mathrm{kN/mm^{2}}$, $\nu=0.3$, $G_{c}=2.7\cdot10^{-3}\,\mathrm{kN/mm}$, $\ell_{0}=0.015\,\mathrm{mm}$, $E_{0}=G_{c}/\ell_{0}=0.18\,\mathrm{kN/mm^{2}}$} \\
Fatigue threshold $\aT$ & AT2: $E_{0}/12=1.50\cdot10^{-2}\,\mathrm{kN/mm^{2}}$; AT1: $0.0176\,\mathrm{kN/mm^{2}}$ & $0.0176\,\mathrm{kN/mm^{2}}$ (AT1 and AT2) \\
\leavevmode{Loading} & \multicolumn{2}{>{\raggedright\arraybackslash}p{0.72\textwidth}}{$R=0$, $16$ load steps per cycle} \\
\midrule
Mesh & \multicolumn{2}{>{\raggedright\arraybackslash}p{0.72\textwidth}}{$h=\ell_{0}/4$ (second order), $h=\ell_{0}/2$ (fourth-order AT2), $h=R_{*}\ell_{0}/4$ (fourth-order AT1)} \\
Phase-field $d=0$ & within $5\,\ell_{0}$ of the top and bottom edges & within $3\,\ell_{0}$ of the pin holes \\
Monotonic peak $P_{\mathrm{mon}}$ & - & \leavevmode{$0.137\,\mathrm{kN}$ (fourth order); $0.142$ (AT1), $0.138\,\mathrm{kN}$ (AT2) (second order)} \\
Failure & $a\ge0.9\,(2L)$ or peak reaction below $10\%$ of its maximum & $N_{f}$: unstable crack; $N_{0.1W}$: crack advance of $0.1\,W$ \\
\bottomrule
\end{tabular}
\end{table}

The SEN-T test is characterized by a square specimen of side $2L=1\,\mathrm{mm}$ with an initial horizontal
pre-crack at $y=0$ and $x\in[0,L]$, entering from the left edge
up to mid-width: geometry and boundary conditions are summarized in Fig.~\ref{fig:geom_sent}{, and all the
parameters of both tests in Table~\ref{tab:params}. For the AT2 functional used on this specimen the fatigue
threshold is $\aT=E_{0}/12$~\cite{Carrara2020}.}
The bottom edge is fully clamped, while a vertical displacement
$u_{y}=u_{\max}\mathcal{T}(t)$ (with $u_{x}=0$) is imposed on the top edge, opening the
specimen in mode~I. The maximum amplitude is varied {from}
{{$u_{\max}=0.5$ to} $4.0\cdot10^{-3}\,\mathrm{mm}$}.

{The C(T) specimen follows the design of ASTM E647~\cite{ASTM_E647} (Fig.~\ref{fig:geom_ct}{)}{, with the
dimensions of Table~\ref{tab:params}.} {The proportions are those of the standard, scaled to a width $W=1\,\mathrm{mm}$; $W$ and the crack lengths are measured from the load line.}}
The material is the same as
for the SEN-T specimen, while for the AT1 functional used here the fatigue
threshold is $\aT=0.0176\,\mathrm{kN/mm^{2}}\simeq0.098\,E_{0}${, equal to the bulk value of the
tensile energy density $\pop$ at the peak reaction of the SEN-T specimen without pre-crack, computed
with the fourth-order AT1 model.}
{The same value is used for both orders of the AT1 functional in the SEN-T comparison of
{Sec.}~\ref{sec:sent}, and also for the comparison of the AT2 orders on this specimen.}
{The pin holes and the notch are embedded in a single tensor-product patch, covering the rectangle
of the specimen, by the finite cell method of {Sec.}~\ref{ssec:fcm}. {The pins {act without friction on} the half of each hole that faces away from the crack plane, the
arcs $\Gamma_{u}$ (upper pin) and $\Gamma_{l}$ (lower pin). {The interaction is imposed weakly by a penalty
formulation, mechanically equivalent to nearly rigid springs normal to the arcs: the} normal displacement of the arcs is tied to the
pin translation $v\,\bm e_{y}$ of the upper pin, the lower pin being fixed, by the penalty energy
\begin{equation}
  \Pi_{p}(\bm u,v)=\frac{\beta}{2}\int_{\Gamma_{u}}\bigl[(\bm u-v\,\bm e_{y})\cdot\bm n\bigr]^{2}\dd\Gamma
  +\frac{\beta}{2}\int_{\Gamma_{l}}(\bm u\cdot\bm n)^{2}\,\dd\Gamma-P\,v,
  \label{eq:pin-penalty}
\end{equation}
{with $\beta$ the penalty parameter,} added to the total energy in Eq.~\eqref{eq:total-energy-fatigue}}{{} (a penalty imposition used on immersed holes in phase-field analyses with the finite cell
method~\cite{Nagaraja2019}; weak form and pin equilibrium in \ref{app:pins})}{, so that the
upper pin carries the force $P=P_{\max}\mathcal{T}(t)$:} unlike the SEN-T specimen, the C(T)
specimen is loaded in force control. The load level is expressed, following Carrara et
al.~\cite{Carrara2020}, by the ratio $P_{\max}/P_{\mathrm{mon}}$ between the peak force of the cycle and
the peak force of a monotonic analysis of the same model on the same mesh, without fatigue and
controlled by the opening of the {pins}{{} (Table~\ref{tab:params})}{.} All the models are discretized on the meshes of the SEN-T specimen
{(}{Sec.}~{\ref{sec:sent}{{} and Table~\ref{tab:params}}).} Two {fatigue} lives are extracted: the
number of cycles to failure $N_{f}$, at which the crack becomes unstable under the applied force, and
the number of cycles $N_{0.1W}$ to a crack advance of $0.1\,W$.}

\subsection{Order and mesh consistency {on the SEN-T specimen}}
\label{sec:sent}

The SEN-T specimen of {Sec.}~\ref{sec:setups} is used to investigate whether the mesh rule of thumb established for quasi-static problems still holds under fatigue, that is, whether the
second- and the fourth-order AT2 functionals {(and, further below, the AT1 ones)} predict {comparable fatigue lives}
even though the fourth-order model operates on a coarser mesh. The second-order {AT2} model is
discretized with $h=\ell_{0}/4$ and the fourth-order one with $h=\ell_{0}/2$. The fourth-order {AT2 model} mesh is thus twice as coarse in each
direction, corresponding to roughly a quarter of the degrees of freedom {(DOF). This is the
pair of meshes on which the two orders attain equal accuracy in quasi-static fracture, in the sense
of~\cite{Greco2024}. For the second-order model, the convergence of the fatigue lives under mesh
refinement has been shown by Carrara et al.~\cite{Carrara2020}, and the spacing $h=\ell_{0}/4$ lies
within the range $h\in[\ell_{0}/5,\,\ell_{0}/3]$ that they identify as a good compromise between
convergence and computational cost}. {To
separate the effect of the order from that of the mesh, the second-order model is also run
on the coarse mesh $h=\ell_{0}/2$, with the same initial notch as the fourth-order model.}

\begin{figure}[!ht]
\centering
\includegraphics[width=0.95\textwidth]{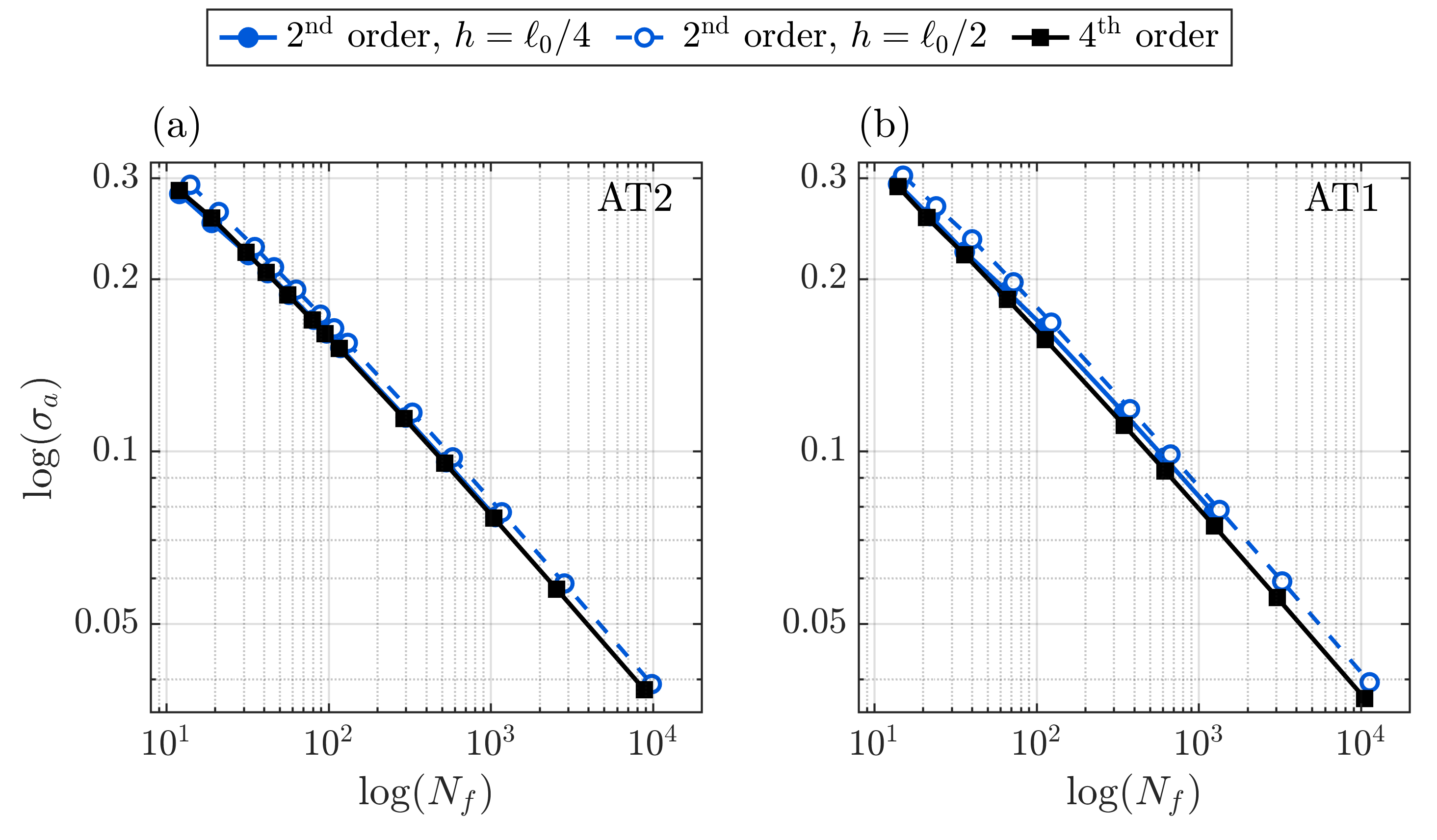}
\caption{{SEN-T test: stress-life ($S$-$N$) response ($\sigma_{a}$ in $\mathrm{kN/mm^{2}}$) of the (a) AT2 and (b) AT1
models, second order on two meshes ($h=\ell_{0}/4$ and $h=\ell_{0}/2$) and fourth order ($h=\ell_{0}/2$ for AT2,
$h=R_{*}\ell_{0}/4$ for AT1).}}
\label{fig:sent_SN}
\end{figure}

{{Fig.~\ref{fig:sent_SN} shows the} stress-life ($S$-$N$) {curves for amplitudes} {from}
{$u_{\max}=0.5$} {to} {$4.0\cdot10^{-3}\,\mathrm{mm}$, and Table~\ref{tab:sent_sel} the lives at five of them (complete
lives in \ref{app:sent}).} The fourth-order
model on the coarse mesh and the second-order model on the fine mesh predict {the same fatigue life, within
$3\%$,} for lives spanning almost two {orders of magnitude}. On the same coarse mesh, instead, the
second-order model overestimates the {life} at every {amplitude, by about $10\%$:} the second-order profile has a
corner at the crack center, which the spline space cannot resolve at $h=\ell_{0}/2$, whereas the smoother
fourth-order profile is accurately represented by the $C^{1}$ basis on the same mesh~\cite{Borden2014,Greco2024}.
On the coarse mesh the fourth-order model {thus} attains the accuracy that the second-order one reaches only on
$h=\ell_{0}/4${, and the} crack patterns at failure of the two orders closely match {(\ref{app:sent}).}}

{The same order equivalence holds for the AT1 functional, whose} fourth-order optimal profile {has the widest support ({Sec.}~\ref{ssec:energy})} and therefore admits the
coarsest mesh~\cite{Greco2025}. The mesh size is tied to the support of the profile,
$h\simeq R_{*}\ell_{0}/4$ with $R_{*}=3.83$. {{Over} the amplitudes {from} {$u_{\max}=1.0$} {to} $4.0\cdot10^{-3}\,\mathrm{mm}$, the
fourth-order lives {agree closely with} the second-order ones on $h=\ell_{0}/4${, i.e.}\ with about $14$ times as
many degrees of freedom, {whereas} the second-order {lives on $h=\ell_{0}/2$} are longer {(Table~\ref{tab:sent_sel}).}} Given this equivalence, {the W\"ohler and
Paris responses of the C(T) specimen {(}{Sec.}~\ref{sec:ct}) are computed with the
fourth-order model, and the two orders are compared on that specimen in terms of lives and crack-growth
rates.}
\begin{table}[!htb]
\centering
\caption{SEN-T test: cycles to failure $N_{f}$ at five of the amplitudes, for the second-order model on two meshes and
the fourth-order model (complete lives, also to a $30\%$ load drop, in Tables~\ref{tab:sent_Nf} and~\ref{tab:sent_Nf_at1}).}
\label{tab:sent_sel}
\small
\begin{tabular}{lllccccc}
\toprule
 & & $u_{\max}\,[10^{-3}\,\mathrm{mm}]$ & $1.0$ & $1.5$ & $2.125$ & $3.0$ & $4.0$\\
\midrule
\multirow{3}{*}{AT2} & \multirow{2}{*}{2$^{\mathrm{nd}}$ order} & $h=\ell_{0}/4$ & $1\,065$ & $298$ & $97$ & $32$ & $12$\\
 & & $h=\ell_{0}/2$ & $1\,167$ & $328$ & $108$ & $35$ & $14$\\
 & 4$^{\mathrm{th}}$ order & $h=\ell_{0}/2$ & $1\,043$ & $292$ & $95$ & $31$ & $12$\\
\midrule
\multirow{3}{*}{AT1} & \multirow{2}{*}{2$^{\mathrm{nd}}$ order} & $h=\ell_{0}/4$ & $1\,232$ & $345$ & $112$ & $36$ & $14$\\
 & & $h=\ell_{0}/2$ & $1\,340$ & $376$ & $123$ & $40$ & $15$\\
 & 4$^{\mathrm{th}}$ order & $h=R_{*}\ell_{0}/4$ & $1\,244$ & $347$ & $113$ & $36$ & $14$\\
\bottomrule
\end{tabular}
\end{table}

\begin{figure}[!ht]
\centering
\includegraphics[width=0.85\textwidth]{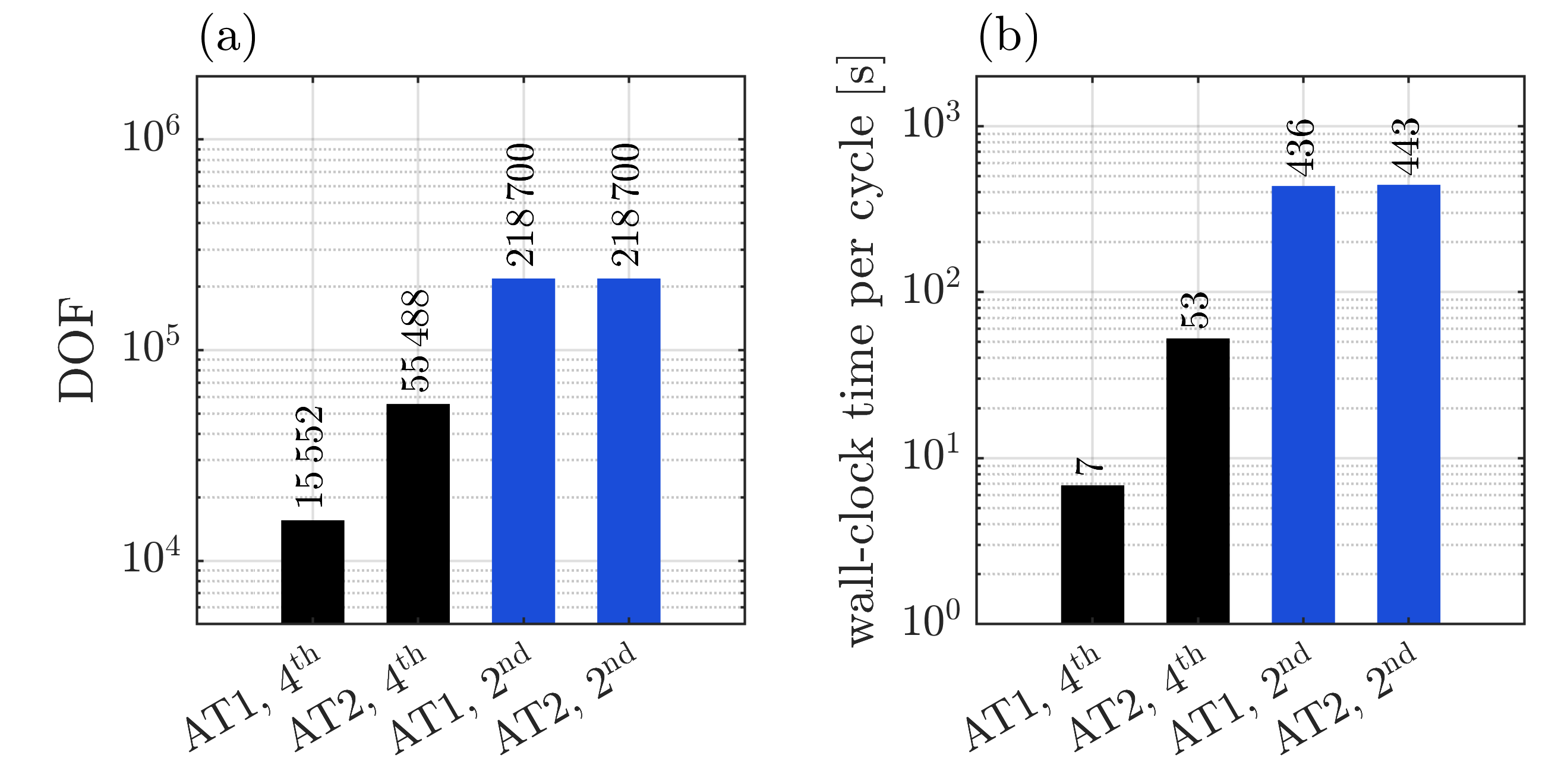}
\caption{{{SEN-T test, $u_{\max}=4\cdot10^{-3}\,\mathrm{mm}$: (a) degrees of freedom and
(b) wall-clock time per cycle of the complete analysis, for the AT1 and AT2 models at second
and fourth order, on the meshes delivering equal accuracy in the sense of~\cite{Greco2024,Greco2025}
(Tables~\ref{tab:sent_Nf} and~\ref{tab:sent_Nf_at1}); Intel Core {i7-12700F processor, one thread
per analysis, eight} analyses at {a time.}}}}
\label{fig:timing}
\end{figure}

Fig.~\ref{fig:timing} reports the spatial degrees of freedom and the \emph{measured} wall-clock time per cycle of the four model/order
combinations, on the meshes that deliver equivalent accuracy. For the AT2 functional the
fourth-order model is about {$8$} times faster per cycle than the second-order one. The saving is
substantially larger for the AT1 functional{, for which the second-order model requires $h=\ell_{0}/4$ to
reproduce the fourth-order {lives: the} fourteenfold reduction in degrees of freedom {makes} the fourth-order
model {about $60$} times faster {per cycle}}\footnote{{Wall-clock time of the complete analysis divided by the number of cycles,
on an Intel Core i7-12700F processor, one thread per analysis, eight analyses at a time.}}{. On the
C(T) specimen the ratio depends on the {load level (Sec.~\ref{sec:cj}).}}

\subsection{{C(T) specimen}: W\"ohler and Paris responses}
\label{sec:ct}

\begin{figure}[!ht]
\centering
\includegraphics[width=0.95\textwidth]{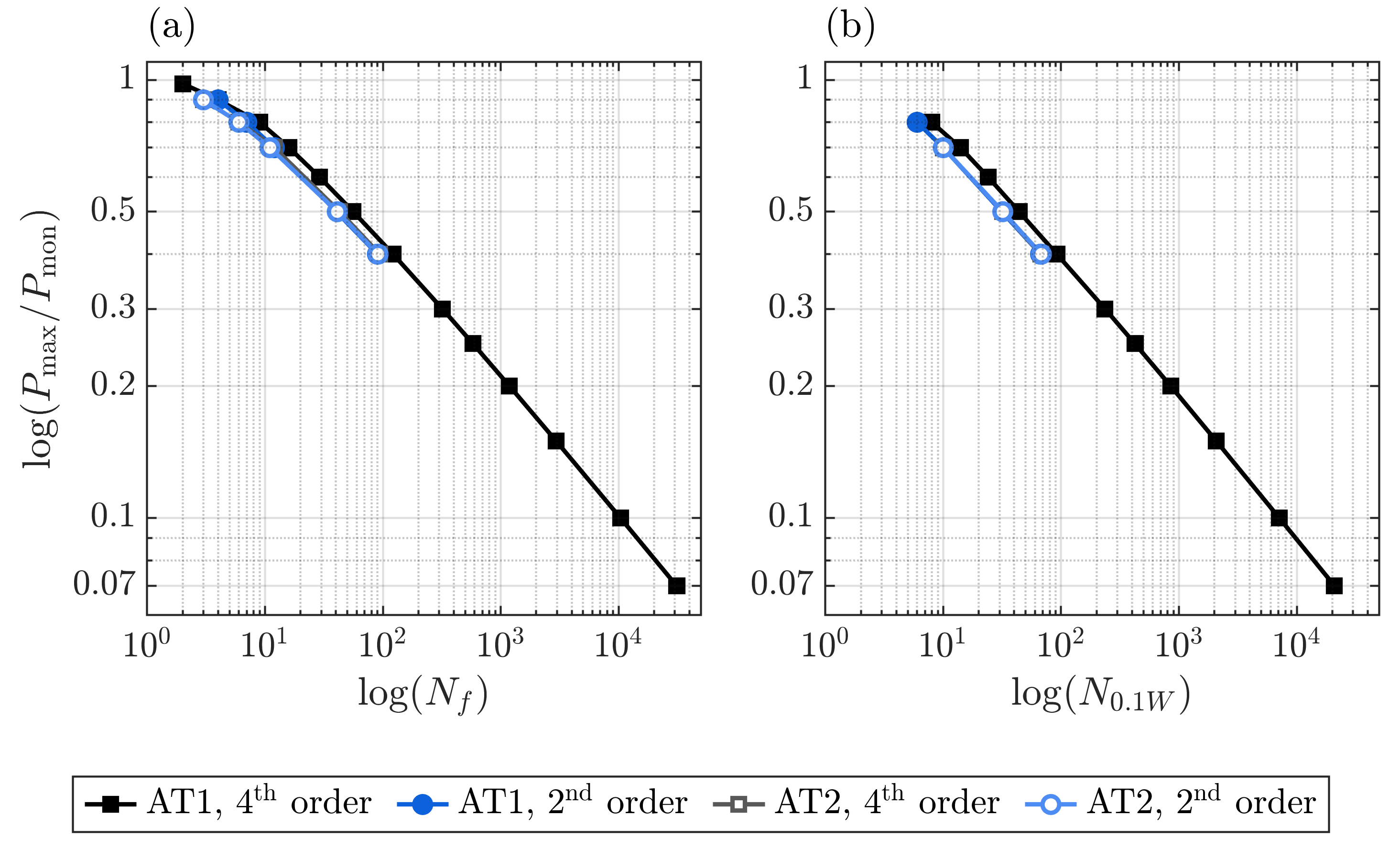}
\caption{{C(T) test, force control, $R=0$: modified W\"ohler curve, peak force of the cycle over
the peak of the monotonic analysis of the same model, $P_{\max}/P_{\mathrm{mon}}$, against (a) the
number of cycles to failure $N_{f}$ and (b) the number of cycles $N_{0.1W}$ to a crack advance of
$0.1\,W$, for the second- and fourth-order AT1 and AT2 models.}}
\label{fig:ct_SN}
\end{figure}

{Since the specimen is pre-cracked, the lives are propagation lives. The modified W\"ohler curve of
the fourth-order AT1 model (Fig.~\ref{fig:ct_SN}) spans {from} $P_{\max}/P_{\mathrm{mon}}=0.07$ {to} $0.98$ and
lives from $2$ to $3.1\cdot10^{4}$ cycles to {failure, and the} life $N_{0.1W}$ to a crack advance of
$0.1\,W$ gives a curve of nearly the same slope.} Consistently with the
asymptotic degradation model, the curve exhibits no endurance limit~\cite{Carrara2020}. {Normalized by their own
monotonic peaks, the two AT2 models return the same lives within one cycle at
$P_{\max}/P_{\mathrm{mon}}\ge0.8$ and within $9\%$ below. The lives of the fourth-order AT1 model,
instead, are longer than those of the second-order one by a factor of $1.29$ {to} {$1.38$} at
$P_{\max}/P_{\mathrm{mon}}=0.4$ {to} {$0.8$,} a difference examined below in terms of crack-growth rates.}

{{Two} regimes are distinguished by the response to the
first loading. At the highest levels, $P_{\max}/P_{\mathrm{mon}}\geq 0.8$, the first loading already
advances the crack, and the life is dominated by the damage produced under the peak load. At
$P_{\max}/P_{\mathrm{mon}}\le0.7$ the first cycle leaves the seed essentially unchanged, and the crack
grows only through the accumulated fatigue degradation. In this range the curve of the fourth-order
AT1 model is {nearly linear} in the bilogarithmic plane, i.e.\ a Basquin law
$P_{\max}/P_{\mathrm{mon}}\propto N_{f}^{\,b}$ with $b\simeq-0.31$, whereas at the highest levels it is
flatter.}

\begin{figure}[p]
\centering
\includegraphics[width=0.95\textwidth]{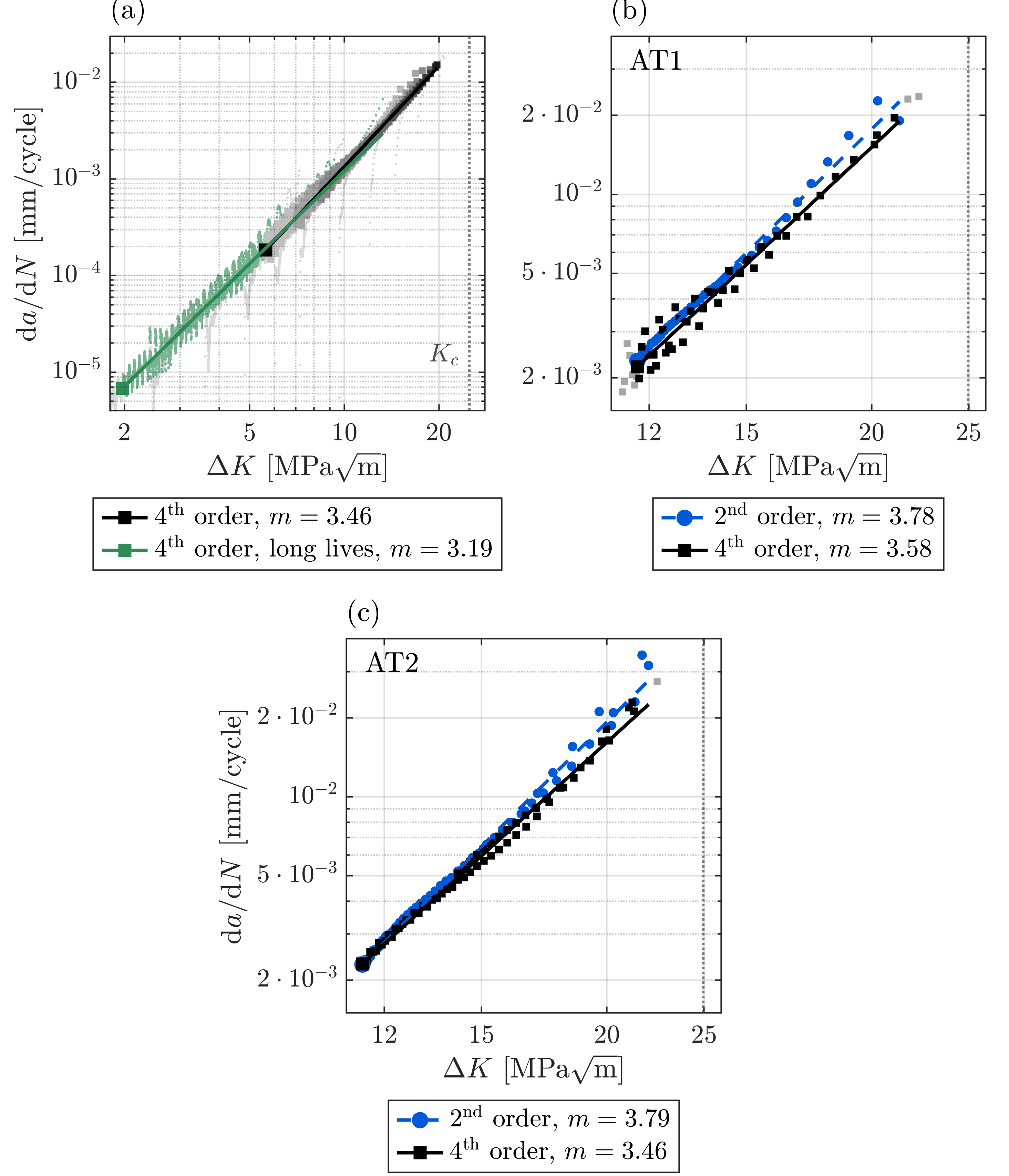}
\caption{{C(T) test: Paris crack-growth rates, with $\Delta K$ from Eq.~\eqref{eq:ct_K} on the
crack length of the interpolated phase-field. (a) Fourth-order AT1 model, seven-point rates: levels
$P_{\max}/P_{\mathrm{mon}}=0.2$ {to} $0.98$ (gray, darker for higher levels) with the fit of
Eq.~\eqref{eq:ct_paris}, and long-life analyses, $P_{\max}/P_{\mathrm{mon}}=0.07$, $0.1$ and $0.15$ (green),
with their fit; light gray: points outside the fitting window; dotted line: $K_{c}$. (b) AT1 and
(c) AT2, second- against fourth-order model, secant rates at $P_{\max}/P_{\mathrm{mon}}=0.4$ {to} $0.9$,
with full symbols in the common window of $\Delta K$ and the corresponding fits; rate ratios in
Table~\ref{tab:ct_orders}.}}
\label{fig:ct_paris}
\end{figure}

{It remains to examine the crack-growth rate. The stress-intensity range is given by the {expression} of
ASTM E647 {for this geometry}~\cite{ASTM_E647}, {and the rates by its seven-point incremental polynomial method,}
excluding the initial transient {and} the points {close to the} critical stress-intensity factor
{$K_{c}=\sqrt{E^{\prime}G_{c}}$, with $E^{\prime}=E/(1-\nu^{2})$, or to the back of the specimen
(\ref{app:paris}).} For the levels {from} $P_{\max}/P_{\mathrm{mon}}=0.2$ {to} {$0.7$} the rates follow the
Paris law (Fig.~\ref{fig:ct_paris}a)
\begin{equation}
\label{eq:ct_paris}
\frac{\mathrm{d}a}{\mathrm{d}N}=C\,\Delta K^{m},\qquad m=3.46,
\end{equation}
with $C$ the Paris coefficient and an exponent close to the value $m\simeq3.5$ reported for the same
model class by Carrara et al.~\cite{Carrara2020}. The long-life analyses,
$P_{\max}/P_{\mathrm{mon}}=0.07$, $0.1$ and $0.15$, extend the curve down to $\Delta K=2.0\,\mathrm{MPa\sqrt{m}}$,
i.e.\ $K_{\max}/K_{c}\simeq0.08$, with $m=3.19${:} the Paris regime spans {an order of magnitude} of $\Delta K$,
most of it far from $K_{c}${, and} the lower exponent of the long lives reflects {the mild} convexity of the
{curve (\ref{app:paris}).
The longest of these analyses, $3.1\cdot10^{4}$ cycles, is resolved cycle by cycle on a single workstation; its
cost, with and without cycle jump, is discussed in Sec.~\ref{sec:cj}.}}

{The two orders are compared at $P_{\max}/P_{\mathrm{mon}}=0.4$ {to} {$0.9$,} in the window of $\Delta K$
common to {both (Fig.~\ref{fig:ct_paris}b,c and \ref{app:paris}). The} second-order rates are $1.08$
times the fourth-order ones {for the AT2 functional and} $1.10$ times {for the AT1 functional.} At
$P_{\max}/P_{\mathrm{mon}}=0.9$, where the first loading already advances the crack, the two orders fail in
the same number of cycles for both functionals.}

\subsection{{Combination with cycle jump}}
\label{sec:cj}
\begin{table}[!b]
\centering
\caption{C(T) test: cycles to failure $N_{f}$ and wall-clock time, cycle by cycle (cbc) and with cycle jump (CJ, resolved
cycles in brackets), at three of the load levels (all levels and the SEN-T specimen in \ref{app:cj}). n.r.: not
run; $^{*}$: estimated time, as in Fig.~\ref{fig:cj_times}.}
\label{tab:cj_sel}
\footnotesize\setlength{\tabcolsep}{2.6pt}
\begin{tabular}{llrrrrrrrr}
\toprule
 & & \multicolumn{4}{c}{fourth order} & \multicolumn{4}{c}{second order}\\
\cmidrule(lr){3-6}\cmidrule(lr){7-10}
 & $P_{\max}/P_{\mathrm{mon}}$ & \twoline{$N_{f}$}{cbc} & \twoline{$N_{f}$, CJ}{[res.]} & \twoline{time}{cbc} & \twoline{time}{CJ} & \twoline{$N_{f}$}{cbc} & \twoline{$N_{f}$, CJ}{[res.]} & \twoline{time}{cbc} & \twoline{time}{CJ}\\
\midrule
\multirow{3}{*}{AT1} & $0.07$ & 31\,039 & 31\,482 [268] & 29.4 h & 20 min & n.r. & 22\,145 [254] & 403 h$^{*}$ & 10.4 h \\
 & $0.2$ & 1187 & 1192 [163] & 1.3 h & 15 min & 876 & 901 [153] & 25.9 h & 8.9 h \\
 & $0.4$ & 122 & 122 [69] & 11 min & 7 min & 90 & 91 [61] & 5.6 h & 4.6 h \\
\midrule
\multirow{3}{*}{AT2} & $0.07$ & 25\,041 & 25\,496 [247] & 83.9 h & 1.6 h & n.r. & 23\,589 [242] & 429 h$^{*}$ & 9.6 h \\
 & $0.2$ & 943 & 956 [161] & 4.8 h & 1.3 h & 900 & 915 [155] & 26.5 h & 8.7 h \\
 & $0.4$ & 94 & 95 [61] & 47 min & 37 min & 91 & 92 [58] & 5.3 h & 4.4 h \\
\bottomrule
\end{tabular}
\end{table}

\begin{figure}[!t]
\centering
\includegraphics[width=0.85\textwidth]{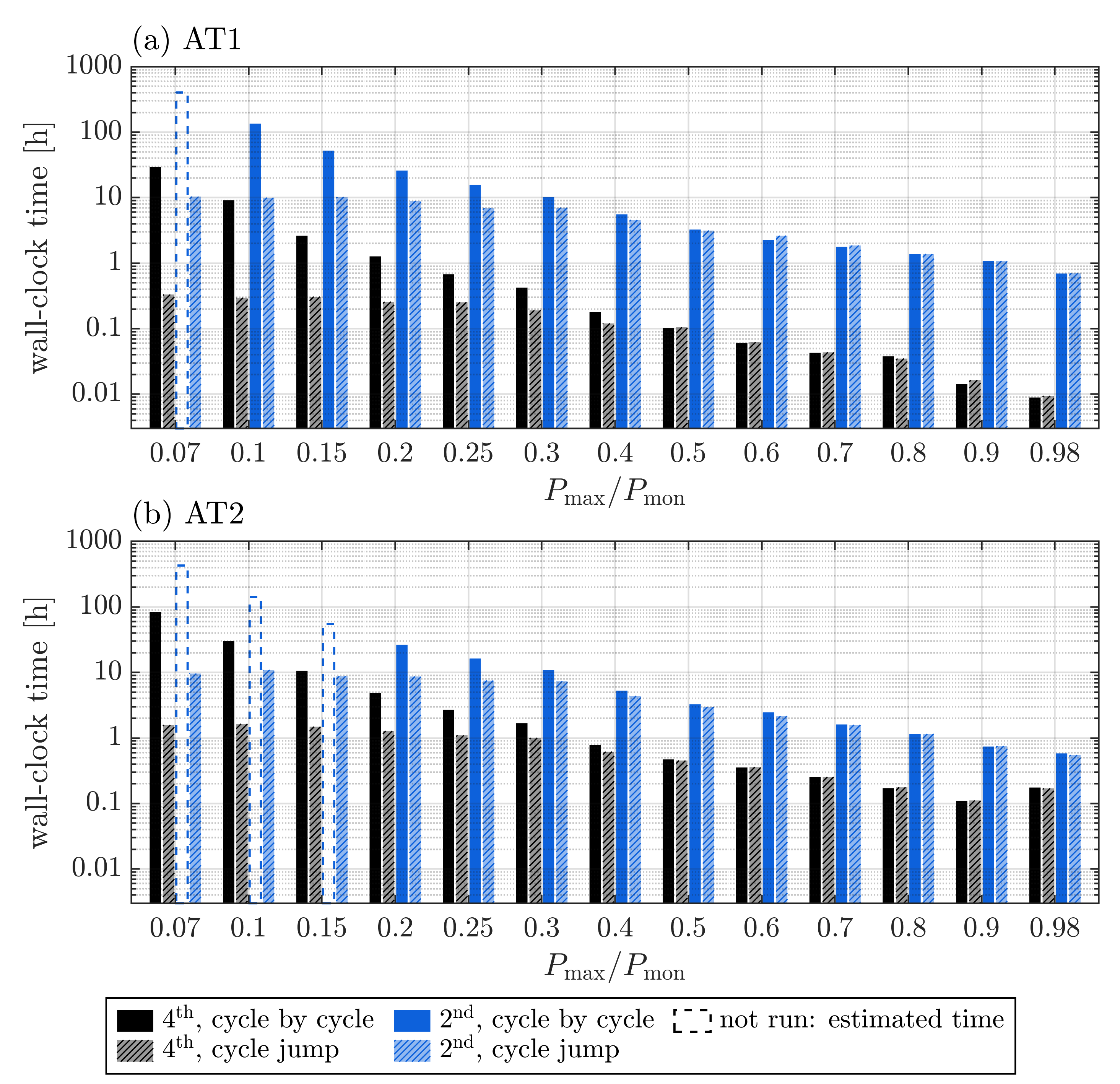}
\caption{{C(T) test: wall-clock time of the complete analysis per load level, for the (a) AT1 and (b) AT2
models at second and fourth order, cycle by cycle (solid bars) and with cycle jump (hatched bars). Dashed
bars: estimated time of the cycle-by-cycle analyses not run, as the cost per cycle of the nearest computed
level times the life with cycle jump (an upper bound, the cost per cycle decreasing with the load). Intel Core
i7-12700F processor, one thread per analysis, eight analyses
at a time.}}
\label{fig:cj_times}
\end{figure}

{The fourth-order regularization reduces the cost of each resolved cycle, whereas cycle-jump schemes
reduce the number of resolved cycles. To show that the two savings combine, the analyses of
Secs.~\ref{sec:sent} and~\ref{sec:ct} are repeated with the adaptive cycle-jump scheme of Heinzmann et
al.~\cite{heinzmann2026acceleration}, summarized in Sec.~\ref{ssec:fatigue-algo}, on the same meshes and
with the same solver settings (complete results in \ref{app:cj}).

The cycle jump reproduces the cycle-by-cycle lives on both specimens (Table~\ref{tab:cj_sel}). Since
it advances the crack by fixed increments of $\ell_{0}/2$, the number of resolved cycles hardly depends on the
life: the gain of the cycle jump grows with the life (Fig.~\ref{fig:cj_times}), whereas the advantage of the
fourth order per resolved cycle is unchanged. The two savings thus multiply: at the lowest load level the
fourth-order AT1 analysis with cycle jump takes minutes, the second-order one hours, and the second-order
analysis cycle by cycle about two weeks (estimated, Table~\ref{tab:cj_sel}).}

\FloatBarrier
\section{Conclusions}
\label{sec:conclusions}

This work has presented a higher-order isogeometric phase-field model for the fatigue of brittle materials and {has shown} that the fourth-order regularization provides a spatial route {towards} {long fatigue lives, of up to a few $10^{4}$ cycles,} that is affordable cycle by cycle, without temporal acceleration.

The second- and fourth-order functionals return {comparable fatigue lives} on the
single-edge-notched tension benchmark{, for both the AT1 and the
AT2 functionals. On the standard compact-tension specimen, embedded in a single spline patch by the
finite cell method and loaded in force control, their lives nearly coincide for AT2,
whereas for AT1 they differ by a nearly constant factor.}
 {On uniform meshes, relative to the second-order model on $h=\ell_{0}/4$,} the fourth-order AT1 functional is {more than an order of magnitude} cheaper per cycle than its second-order counterpart, which {makes}
{cycle-by-cycle analyses of up to a few $10^{4}$ cycles}
tractable on a single workstation{, in feasible computational time}. {Combined with an adaptive
cycle-jump scheme, which reproduces the cycle-by-cycle lives on both specimens, the spatial saving multiplies
the temporal one: the number of resolved cycles hardly depends on the life, so that the fourth order keeps
its advantage per resolved cycle.}

On the {standard} compact-tension geometry the model reproduces both a
Basquin-type {load-life} curve{, with a transition from damage- to fatigue-dominated lives,} and a Paris
crack-growth regime.

{Three limitations delimit the scope of these results and motivate future work. First, the
absolute crack-growth \emph{rate} (the Paris coefficient $C$) is not predicted: it scales with the inverse of the fatigue threshold $\aT$ and, at finite $\ell_{0}$, depends on the regularization length.
 Second, a quantitatively validated, size-independent stress-life curve is beyond the reach of the present brittle model: the high-cycle stress-life response of engineering alloys is governed by crack \emph{nucleation}, surface finish, defects and micro-plasticity, which a phase-field model seeded from a notch does not {represent}{. For} this reason no quantitative comparison with experimental stress-life data is attempted here. Third, all the
analyses are run at a single load ratio, so that the load-ratio dependence of the response is not
assessed, and the asymptotic degradation function yields neither a crack-growth threshold nor an
endurance limit.}

Looking ahead, the present framework can be advanced along {two} complementary directions. {First}, replacing the globally fine mesh with adaptive local refinement through THB-splines~\cite{Verhelst2026} would concentrate the degrees of freedom around the moving crack tip, further lowering the spatial cost while preserving the higher-order accuracy. {Second}, extending the formulation to Kirchhoff-Love shells~{\cite{kiendl2015isogeometric,kiendl2016phase}} would open the way to fatigue simulations of thin-walled structures, providing a framework closer to laboratory-scale structural tests. {The comparison of the two
orders, carried out here on straight mode-I cracks as in most of the fatigue literature, can also be
extended to curved and mixed-mode crack paths, on which the accuracy of the fourth-order model has
been shown in quasi-static fracture~\cite{Greco2025}.}

\FloatBarrier

\section*{CRediT authorship contribution statement}
{\textbf{Luigi Greco:} Conceptualization, Methodology, Formal analysis, Investigation, Writing - original draft.
\textbf{Lars Radtke:} Writing - review \& editing.
\textbf{Massimo Carraturo:} Resources, Writing - review \& editing.
\textbf{Ernst Rank:} Writing - review \& editing.
\textbf{Alessandro Reali:} Funding acquisition, Supervision, Writing - review \& editing.
\textbf{Simone Morganti:} Supervision, Writing - review \& editing.}

\section*{Declaration of competing interest}
The authors declare that they have no known competing financial interests or personal
relationships that could have appeared to influence the work reported in this paper.

\section*{Data availability}
The data generated and analyzed during the current study are available from the
corresponding author on reasonable request. The in-house code developed for this study is not
publicly available.

\section*{Declaration of generative AI and AI-assisted technologies in the manuscript preparation process}
{During the preparation of this work the authors used Claude (Anthropic) for language editing and for writing the scripts that plot the
computed data. After using this tool, the authors reviewed and edited the content as needed and take full responsibility for the
content of the publication.}

\section*{Acknowledgements}
{\textbf{A. Reali} and \textbf{L. Greco} acknowledge the support of the Italian Ministry of University and Research (MUR) through the
PRIN project COSMIC (No.~2022A79M75), funded by the European Union - Next Generation EU. In addition, \textbf{A. Reali} is a
member of the Gruppo Nazionale Calcolo Scientifico-Istituto Nazionale di Alta Matematica (GNCS-INDAM), and acknowledges
the contribution of the National Recovery and Resilience Plan, Mission 4 Component 2 - Investment 1.4 - NATIONAL CENTER
FOR HPC, BIG DATA AND QUANTUM COMPUTING, spoke 6. \textbf{L. Radtke} acknowledges the funding provided by the Deutsche
Forschungsgemeinschaft (DFG, German Research Foundation), project number 505623442. \textbf{M. Carraturo} acknowledges the support of
Regione Lombardia through the Coll e Innov M.A.R.S. Project ID 6045861 (PR FESR 2021-2027, Collabora \& Innova).}

\clearpage
\appendix
\makeatletter\@addtoreset{figure}{section}\@addtoreset{table}{section}\makeatother

\section{{C(T) specimen: pin loading and stress-intensity factor}}
\label{app:pins}
{With the penalty energy of Eq.~\eqref{eq:pin-penalty},} {the weak form of the equilibrium
gains the terms $\beta\int_{\Gamma_{u}}[(\bm u-v\,\bm e_{y})\cdot\bm n]\,(\delta\bm u\cdot\bm n)\,\dd\Gamma
+\beta\int_{\Gamma_{l}}(\bm u\cdot\bm n)(\delta\bm u\cdot\bm n)\,\dd\Gamma$, and the equilibrium of the
upper pin reads $\beta\int_{\Gamma_{u}}[(v\,\bm e_{y}-\bm u)\cdot\bm n]\,(\bm e_{y}\cdot\bm n)\,\dd\Gamma=P$. The
pin translation $v$, i.e.\ the load-line opening, is condensed into the stiffness matrix, so that the
upper pin carries the force $P=P_{\max}\mathcal{T}(t)$.}
{On this discretization, with the notch alone, the}
{stress-intensity factor obtained from the compliance derivative through the Irwin-Kies
relation~\cite{IrwinKies1954} agrees with the ASTM E647 expression used in {\ref{app:paris}} within
$3.1\%$ at $a/W=0.25$ and $0.45$.}

\section{{SEN-T specimen: complete results}}
\label{app:sent}
\begin{figure}[!t]
\centering
\includegraphics[width=0.95\textwidth]{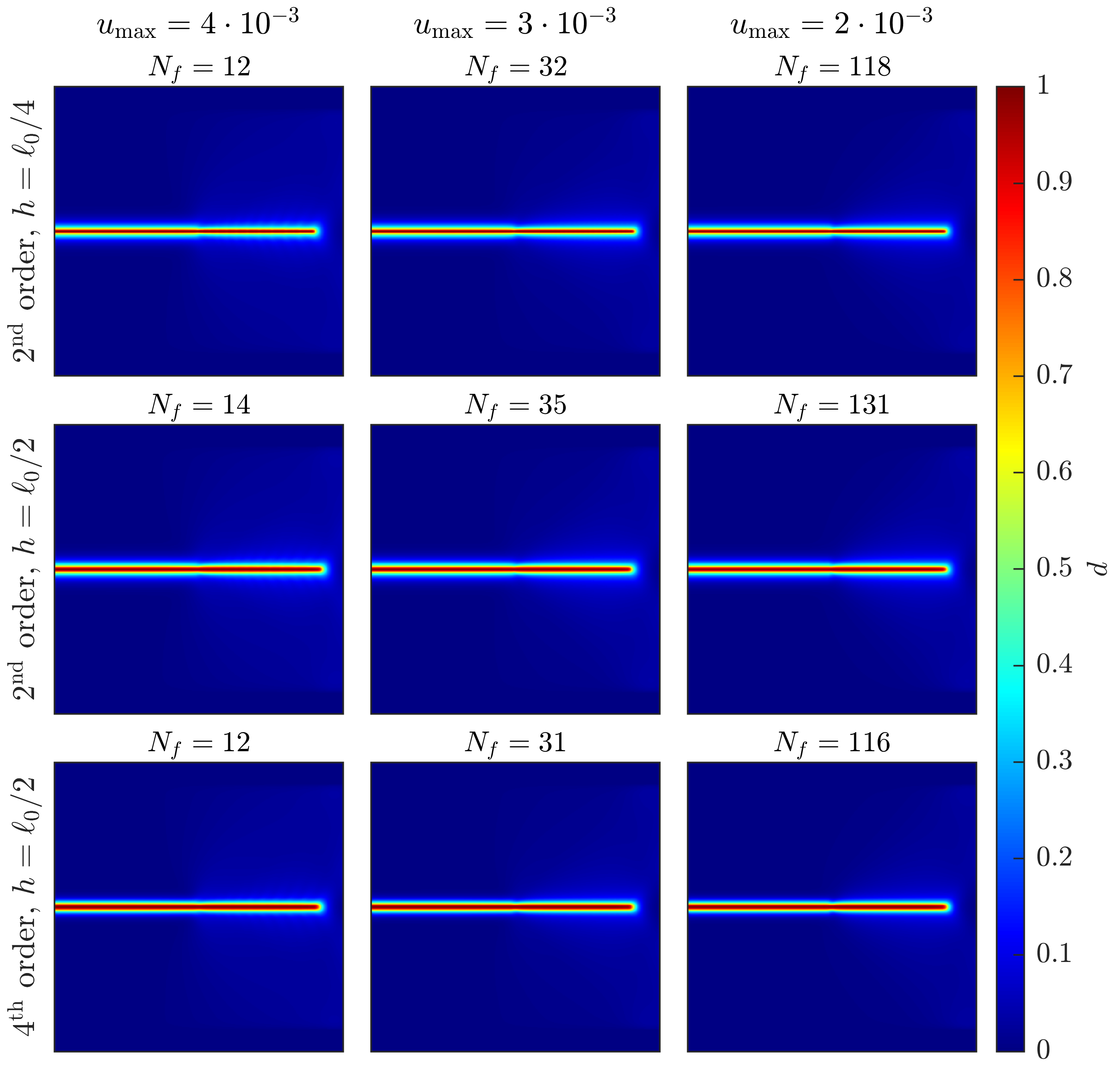}
\caption{{{SEN-T test (AT2): phase-field crack pattern at failure for three amplitudes, for the second-order model on two meshes ($h=\ell_{0}/4$, top row; $h=\ell_{0}/2$, middle row) and for the fourth-order model on the coarser mesh ($h=\ell_{0}/2$, bottom row).}}}
\label{fig:sent_crack}
\end{figure}

{This appendix collects the complete lives of the SEN-T specimen summarized in Sec.~\ref{sec:sent}
(Tables~\ref{tab:sent_Nf} and~\ref{tab:sent_Nf_at1}), the crack patterns at failure (Fig.~\ref{fig:sent_crack}) and the cycle-by-cycle
histories of the two orders.}
{On the coarse mesh $h=\ell_{0}/2$ the second-order model does not reproduce the fatigue lives: it overestimates
them by about $10\%$ for both functionals, and requires $h=\ell_{0}/4$ to match the fourth-order model.}

\begin{table}[!b]
\centering
\caption{{SEN-T test (AT2): number of cycles to failure $N_{f}$ {(crack-length criterion) and to a $30\%$ load drop, $N_{30}$,} of the second-order model on two meshes and of the fourth-order model on the coarser mesh, for the amplitudes {{from} $u_{\max}=0.5$ {to} $4.0\cdot10^{-3}\,\mathrm{mm}$ (-: not computed cycle by cycle)}.}}
\label{tab:sent_Nf}
\footnotesize\setlength{\tabcolsep}{2.3pt}
\begin{tabular}{lllccccccccccccc}
\toprule
\multicolumn{3}{l}{$u_{\max}\,[10^{-3}\,\mathrm{mm}]$} & $0.5$ & $0.75$ & $1$ & $1.25$ & $1.5$ & $2$ & $2.125$ & $2.25$ & $2.5$ & $2.75$ & $3$ & $3.5$ & $4$\\
\midrule
\multirow{4}{*}{2$^{\mathrm{nd}}$ order} & \multirow{2}{*}{$h=\ell_{0}/4$} & $N_{f}$ & - & - & $1\,065$ & $530$ & $298$ & $118$ & $97$ & $81$ & $57$ & $42$ & $32$ & $19$ & $12$\\
 & & $N_{30}$ & - & - & $708$ & $353$ & $198$ & $77$ & $62$ & $50$ & $35$ & $25$ & $19$ & $12$ & $8$\\
 & \multirow{2}{*}{$h=\ell_{0}/2$} & $N_{f}$ & $9\,803$ & $2\,835$ & $1\,167$ & $582$ & $328$ & $131$ & $108$ & $89$ & $63$ & $46$ & $35$ & $21$ & $14$\\
 & & $N_{30}$ & $6\,732$ & $1\,947$ & $801$ & $400$ & $225$ & $90$ & $74$ & $61$ & $42$ & $30$ & $23$ & $14$ & $9$\\
\midrule
\multirow{2}{*}{4$^{\mathrm{th}}$ order} & \multirow{2}{*}{$h=\ell_{0}/2$} & $N_{f}$ & $8\,818$ & $2\,542$ & $1\,043$ & $519$ & $292$ & $116$ & $95$ & $79$ & $56$ & $41$ & $31$ & $19$ & $12$\\
 & & $N_{30}$ & $5\,836$ & $1\,677$ & $686$ & $341$ & $192$ & $75$ & $61$ & $50$ & $35$ & $25$ & $19$ & $11$ & $8$\\
\bottomrule
\end{tabular}
\end{table}

\begin{table}[!t]
\centering
\caption{SEN-T test (AT1): number of cycles to failure $N_{f}$ (crack-length criterion) and to a $30\%$
load drop, $N_{30}$, of the second-order model on two meshes and of the fourth-order model on the mesh $h=R_{*}\ell_{0}/4$,
for the amplitudes {from $u_{\max}=0.5$ to $4.0\cdot10^{-3}\,\mathrm{mm}$ (-: not computed cycle by cycle)}.}
\label{tab:sent_Nf_at1}
\small\setlength{\tabcolsep}{3.2pt}
\begin{tabular}{lllcccccccccc}
\toprule
\multicolumn{3}{l}{$u_{\max}\,[10^{-3}\,\mathrm{mm}]$} & $0.5$ & $0.75$ & $1$ & $1.25$ & $1.5$ & $2.125$ & $2.5$ & $3$ & $3.5$ & $4$\\
\midrule
\multirow{4}{*}{2$^{\mathrm{nd}}$ order} & \multirow{2}{*}{$h=\ell_{0}/4$} & $N_{f}$ & - & - & $1\,232$ & $613$ & $345$ & $112$ & $66$ & $36$ & $22$ & $14$\\
 & & $N_{30}$ & - & - & $888$ & $442$ & $248$ & $74$ & $43$ & $24$ & $14$ & $9$\\
 & \multirow{2}{*}{$h=\ell_{0}/2$} & $N_{f}$ & $11\,288$ & $3\,261$ & $1\,340$ & $668$ & $376$ & $123$ & $72$ & $40$ & $24$ & $15$\\
 & & $N_{30}$ & $8\,392$ & $2\,426$ & $997$ & $497$ & $280$ & $90$ & $51$ & $28$ & $17$ & $11$\\
\midrule
\multirow{2}{*}{4$^{\mathrm{th}}$ order} & \multirow{2}{*}{$h=R_{*}\ell_{0}/4$} & $N_{f}$ & $10\,521$ & $3\,032$ & $1\,244$ & $618$ & $347$ & $113$ & $66$ & $36$ & $21$ & $14$\\
 & & $N_{30}$ & $7\,268$ & $2\,093$ & $860$ & $427$ & $240$ & $77$ & $45$ & $24$ & $14$ & $9$\\
\bottomrule
\end{tabular}
\end{table}

\begin{figure}[p]
\centering
\includegraphics[width=0.95\textwidth]{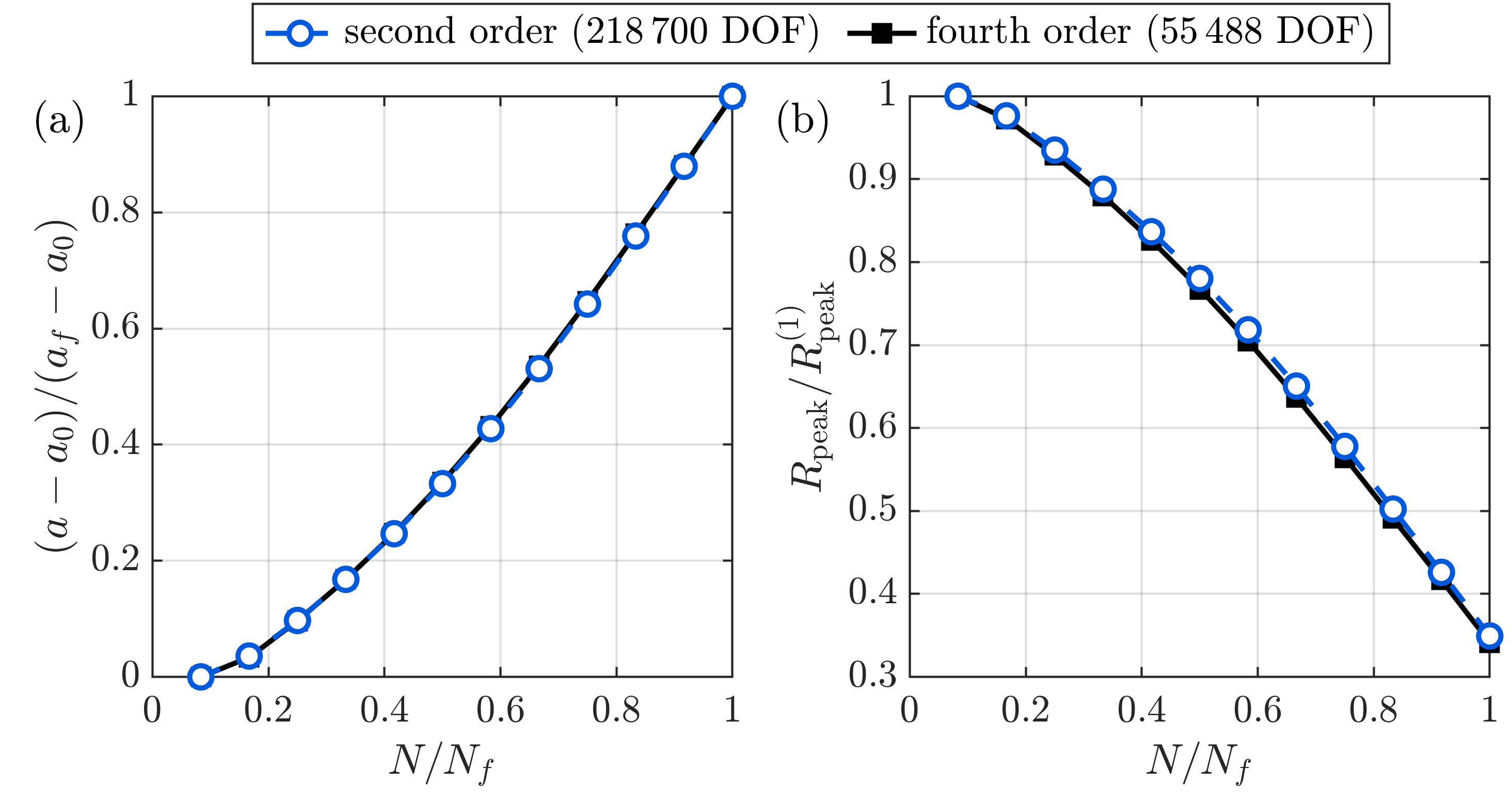}
\caption{{SEN-T test (AT2, $u_{\max}=4\cdot10^{-3}\,\mathrm{mm}$): cycle-by-cycle order
comparison of (a) the normalized crack advance $(a-a_{0})/(a_{f}-a_{0})${, with $a_{0}$ and
$a_{f}$ the crack lengths at the first cycle and at $N_{f}$,} and (b) the normalized
peak reaction $R_{\mathrm{peak}}/R_{\mathrm{peak}}^{(1)}$, both against the normalized cycle
count $N/N_{f}$, for the second- and the fourth-order AT2 models.}}
\label{fig:sent_order}

\vspace{4mm}
\includegraphics[width=0.95\textwidth]{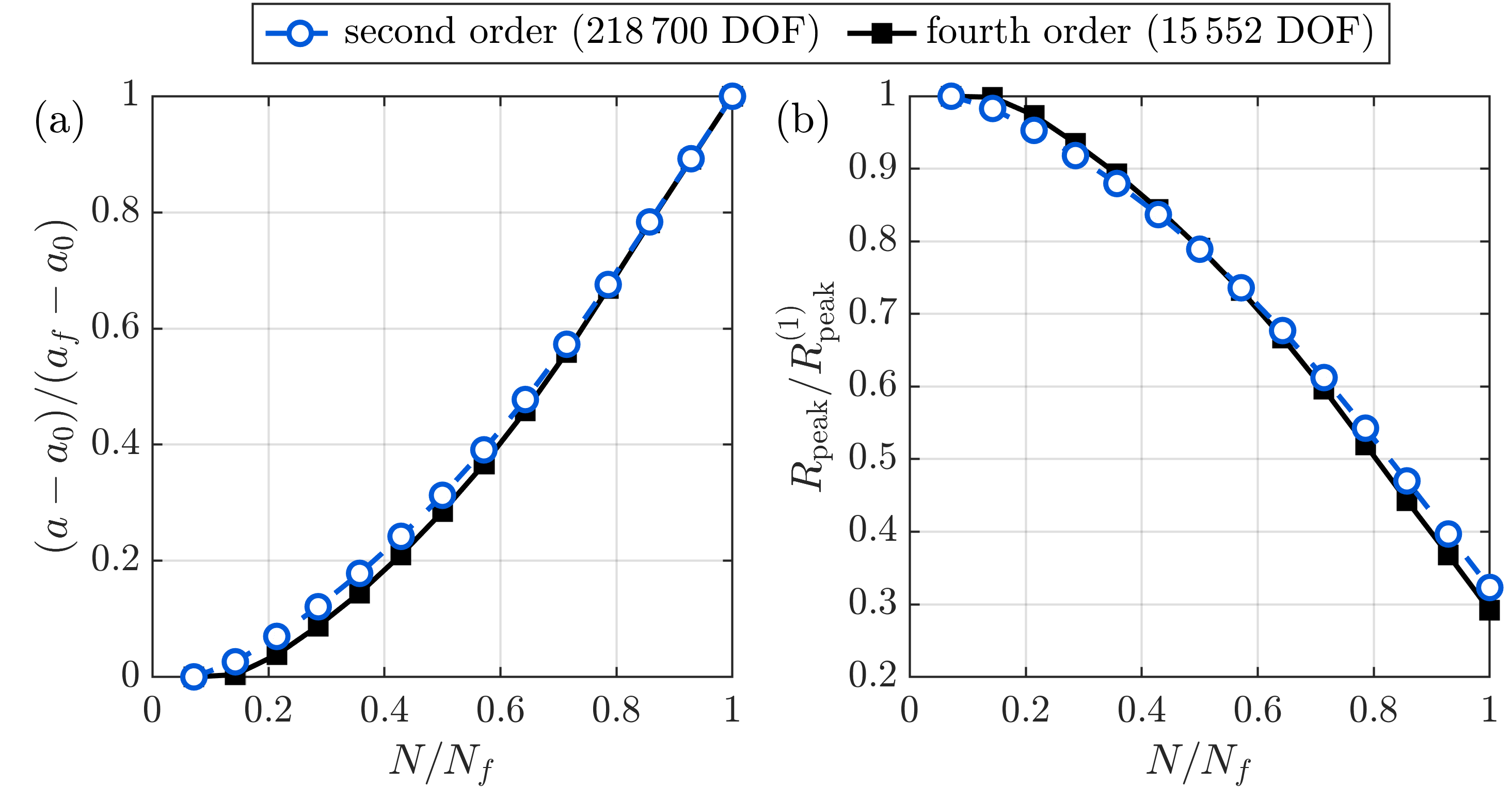}
\caption{{SEN-T test (AT1, $u_{\max}=4\cdot10^{-3}\,\mathrm{mm}$): cycle-by-cycle order
comparison of (a) the normalized crack advance $(a-a_{0})/(a_{f}-a_{0})${, with $a_{0}$ and
$a_{f}$ the crack lengths at the first cycle and at $N_{f}$,} and (b) the normalized
peak reaction $R_{\mathrm{peak}}/R_{\mathrm{peak}}^{(1)}$, both against $N/N_{f}$.}}
\label{fig:at1_order}
\end{figure}

Beyond the fatigue life, the two orders reproduce the same crack-growth history and the same
stiffness degradation cycle by cycle. Fig.~\ref{fig:sent_order} compares, at
$u_{\max}=4\cdot10^{-3}\,\mathrm{mm}$, the normalized crack advance and the normalized peak
reaction of the second- and fourth-order models against the normalized cycle count: {the two models yield closely
matching curves for both quantities.}
{The same holds for the AT1 functional:} on the SEN-T benchmark at $u_{\max}=4\cdot10^{-3}\,\mathrm{mm}$ the second- and
fourth-order models predict comparable normalized crack advance and peak-reaction
softening, with the same life $N_{f}=14$ {within the one-cycle resolution} (Fig.~\ref{fig:at1_order}). The two normalized
histories {differ by less than $0.05$} over the entire life.

\FloatBarrier
\section{{C(T) specimen: crack-growth rates and comparison of the orders}}
\label{app:paris}
{The specimen having the proportions of ASTM E647, the stress-intensity range is given by the standard
expression~\cite{ASTM_E647}
\begin{equation}
\label{eq:ct_K}
\Delta K=\frac{\Delta P}{B\sqrt{W}}\,\frac{2+\xi}{(1-\xi)^{3/2}}\,
\bigl(0.886+4.64\,\xi-13.32\,\xi^{2}+14.72\,\xi^{3}-5.6\,\xi^{4}\bigr),
\end{equation}
with $\xi=a/W$ and $\Delta P=P_{\max}$ at every cycle, the load amplitude being constant and $R=0$. The rates $\mathrm{d}a/\mathrm{d}N$ are computed with the seven-point
incremental polynomial method of ASTM E647~\cite{ASTM_E647}, excluding the initial transient (the
first $R_{*}\ell_{0}$ of crack advance), the points with $K_{\max}>0.8\,K_{c}$, with
$K_{c}=\sqrt{E'G_{c}}\simeq25\,\mathrm{MPa\sqrt{m}}$ the plane-strain critical stress-intensity factor
corresponding to $G_{c}$ and $E'=E/(1-\nu^{2})$, and crack lengths beyond $a=0.70\,W$, where the
remaining ligament is short. For the levels {from} $P_{\max}/P_{\mathrm{mon}}=0.2$ {to} $0.7$, the higher ones
leaving no point in this window, {$\Delta K$} {goes from} {$5.6$} {to} {$19.7\,\mathrm{MPa\sqrt{m}}$}.
Over {the range covered by all the levels the Paris} curve is mildly convex in the bilogarithmic plane, its
local slope rising from about $3.2$ at $\Delta K\simeq2$ {to} $5\,\mathrm{MPa\sqrt{m}}$ to about $3.6$ at $12$
{to} $20\,\mathrm{MPa\sqrt{m}}$, so that the lower exponent of the long lives reflects mainly the range of
$\Delta K$ they cover.}

{The two orders are compared at $P_{\max}/P_{\mathrm{mon}}=0.4$ {to} $0.9$ (Table~\ref{tab:ct_orders} and
Fig.~\ref{fig:ct_paris}b,c). Since the analyses at the highest levels last only a few cycles, the
rates are secant rates between consecutive cycles, compared in the window of $\Delta K$ common to the
two orders, $\Delta K\simeq11.4$ {to} $22\,\mathrm{MPa\sqrt{m}}$, with $K_{\max}\le0.9\,K_{c}$. In this
window, close to $K_{c}$, the exponents of both orders, $3.5$ {to} $3.8$, exceed that of
Eq.~\eqref{eq:ct_paris}, consistently with the convexity of the Paris curve. For the AT2 functional,
the second-order rates are $1.08$ times the fourth-order ones and the lives differ by at most $9\%$.
For the AT1 functional, the second-order model grows $1.10$ times faster at equal $\Delta K$, and its
lives are $1.29$ {to} {$1.38$} times shorter at $P_{\max}/P_{\mathrm{mon}}=0.4$ {to} $0.8$. At
$P_{\max}/P_{\mathrm{mon}}=0.9$, where the first loading already advances the crack, the two orders fail
in the same number of cycles for both functionals.}

\begin{table}[!t]
\centering
\caption{C(T) test, force control: comparison of the second- and fourth-order models. Top: Paris exponents $m$ in
the window of $\Delta K$ common to the two orders ($K_{\max}\le0.9\,K_{c}$) and ratio of the second- to
the fourth-order crack-growth rate at equal $\Delta K$ (common exponent); bottom: ratio of the fourth-
to the second-order lives $N_{f}$ and $N_{0.1W}$ at equal $P_{\max}/P_{\mathrm{mon}}$ (-: level not
computed, or failure before a crack advance of $0.1\,W$).}
\label{tab:ct_orders}
\small
\begin{tabular}{lcccc}
\toprule
 & window of $\Delta K$ $[\mathrm{MPa\sqrt{m}}]$ & $m$, 2$^{\mathrm{nd}}$ & $m$, 4$^{\mathrm{th}}$ & rate 2$^{\mathrm{nd}}$/4$^{\mathrm{th}}$\\
\midrule
AT1 & $11.7$ {to} $21.3$ & $3.78$ & $3.58$ & $1.10$\\
AT2 & $11.4$ {to} $22.0$ & $3.79$ & $3.46$ & $1.08$\\
\bottomrule
\end{tabular}

\vspace{3mm}
\begin{tabular}{llcccccc}
\toprule
 & & \multicolumn{6}{c}{$P_{\max}/P_{\mathrm{mon}}$}\\
\cmidrule(lr){3-8}
 & & $0.9$ & $0.8$ & $0.7$ & {$0.6$} & $0.5$ & $0.4$\\
\midrule
\multirow{2}{*}{AT1} & $N_{f}$, 4$^{\mathrm{th}}$/2$^{\mathrm{nd}}$ & $1.00$ & $1.29$ & $1.33$ & {$1.38$} & {$1.37$} & $1.36$\\
 & $N_{0.1W}$, 4$^{\mathrm{th}}$/2$^{\mathrm{nd}}$ & - & $1.33$ & $1.40$ & - & - & $1.37$\\
\midrule
\multirow{2}{*}{AT2} & $N_{f}$, 4$^{\mathrm{th}}$/2$^{\mathrm{nd}}$ & $1.00$ & $1.00$ & $1.09$ & {$1.05$} & $1.05$ & $1.03$\\
 & $N_{0.1W}$, 4$^{\mathrm{th}}$/2$^{\mathrm{nd}}$ & - & - & $1.00$ & - & $1.00$ & $0.99$\\
\bottomrule
\end{tabular}
\end{table}

\begin{figure}[!t]
\centering
\includegraphics[width=0.95\textwidth]{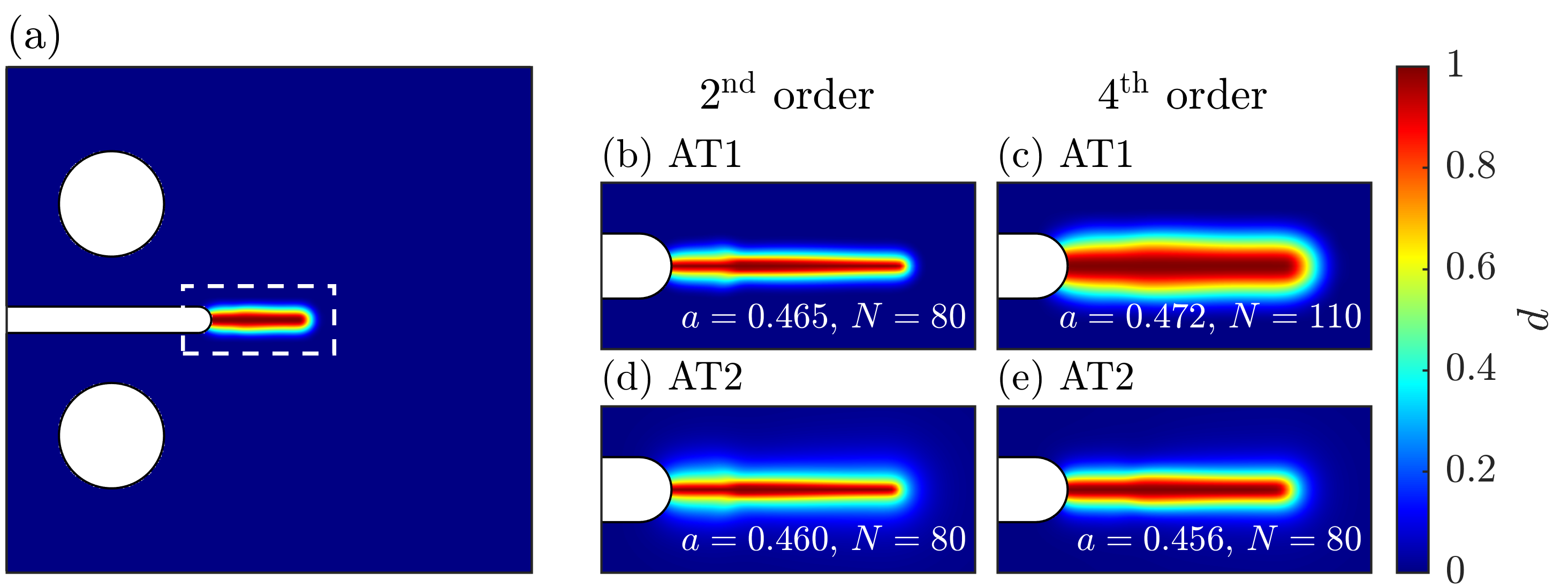}
\caption{{C(T) test, $P_{\max}/P_{\mathrm{mon}}=0.4$: phase-field crack pattern at about the same
crack length, $a\simeq0.46\,\mathrm{mm}$. (a) Whole specimen, fourth-order AT1 model, with the window
of the close-ups (dashed); (b)-(e) close-ups of the crack band for the second-order (left) and
fourth-order (right) AT1 (top) and AT2 (bottom) models, with the crack length $a$ in $\mathrm{mm}$
and the cycle $N$ (lives $N_{f}=90$, $122$, $91$ and $94$, respectively).}}
\label{fig:ct_crack}
\end{figure}

{The crack patterns of the four models at $P_{\max}/P_{\mathrm{mon}}=0.4$ are compared at about the
same crack length in Fig.~\ref{fig:ct_crack}: the crack follows the same straight path in all of
them, and the band of the fourth-order AT1 model is visibly wider than that of the second-order one,
consistently with the wider support of its optimal profile {(}{Sec.}~\ref{ssec:energy}).}

{Finally, a remark on the labels used for the lives.}
{Following the conventional
partition of fatigue life, a low-cycle regime, associated with appreciable cyclic
plasticity~\cite{Suresh1998} and conventionally taken to extend up to about $10^{4}$ cycles, is
distinguished from a high-cycle regime beyond it.}
Since the present model is linear elastic up to fracture and contains no plasticity, there is no
plastic-to-elastic transition and hence no physically defined boundary between the two: throughout,
the labels \emph{low-cycle} and \emph{high-cycle} are used in the purely nominal sense of low and
high cycle counts to failure (equivalently, high and low load amplitude), rather than as the
classical plasticity-based regimes. The present sweep runs from {lives of a few cycles} at the
highest amplitudes {up} to lives of {$3.1\cdot10^{4}$} cycles, reaching into the high-cycle range.

\section{{Cycle jump: scheme, parameters and complete results}}
\label{app:cj}
\begin{table}[!t]
\centering
\caption{C(T) test: cycles to failure $N_{f}$ and wall-clock time of the complete analysis, cycle by cycle (cbc) and
with cycle jump (CJ, resolved cycles in brackets), for the AT1 and AT2 models at fourth order ($h=R_{*}\ell_{0}/4$ and
$h=\ell_{0}/2$) and second order ($h=\ell_{0}/4$). n.r.: not run; $^{*}$: estimated time, cost per cycle of the nearest computed level times the life with cycle jump (an upper bound). One thread per analysis, eight analyses at a time, Intel Core i7-12700F.}
\label{tab:cj_ct}
\footnotesize\setlength{\tabcolsep}{2.3pt}
\begin{tabular}{llrrrrrrrr}
\toprule
 & & \multicolumn{4}{c}{fourth order} & \multicolumn{4}{c}{second order}\\
\cmidrule(lr){3-6}\cmidrule(lr){7-10}
 & $P_{\max}/P_{\mathrm{mon}}$ & \twoline{$N_{f}$}{cbc} & \twoline{$N_{f}$, CJ}{[res.]} & \twoline{time}{cbc} & \twoline{time}{CJ} & \twoline{$N_{f}$}{cbc} & \twoline{$N_{f}$, CJ}{[res.]} & \twoline{time}{cbc} & \twoline{time}{CJ}\\
\midrule
\multirow{13}{*}{AT1} & $0.07$ & 31\,039 & 31\,482 [268] & 29.4 h & 20 min & n.r. & 22\,145 [254] & 403 h$^{*}$ & 10.4 h \\
 & $0.1$ & 10\,371 & 10\,436 [223] & 9.1 h & 18 min & 7400 & 7602 [226] & 135 h & 10.0 h \\
 & $0.15$ & 2941 & 2962 [198] & 2.6 h & 18 min & 2144 & 2211 [190] & 52.2 h & 10.2 h \\
 & $0.2$ & 1187 & 1192 [163] & 1.3 h & 15 min & 876 & 901 [153] & 25.9 h & 8.9 h \\
 & $0.25$ & 580 & 583 [139] & 41 min & 15 min & 430 & 439 [120] & 15.7 h & 6.9 h \\
 & $0.3$ & 320 & 322 [114] & 25 min & 11 min & 236 & 241 [99] & 10.1 h & 7.0 h \\
 & $0.4$ & 122 & 122 [69] & 11 min & 7 min & 90 & 91 [61] & 5.6 h & 4.6 h \\
 & $0.5$ & 56 & 57 [48] & 6 min & 6 min & 41 & 41 [34] & 3.3 h & 3.1 h \\
 & $0.6$ & 29 & 29 [25] & 4 min & 4 min & 21 & 22 [20] & 2.3 h & 2.6 h \\
 & $0.7$ & 16 & 16 [15] & 3 min & 3 min & 12 & 12 [12] & 1.8 h & 1.9 h \\
 & $0.8$ & 9 & 9 [9] & 2 min & 2 min & 7 & 7 [7] & 1.4 h & 1.4 h \\
 & $0.9$ & 4 & 4 [4] & $<$1 min & $<$1 min & 4 & 4 [4] & 1.1 h & 1.1 h \\
 & $0.98$ & 2 & 2 [2] & $<$1 min & $<$1 min & 2 & 2 [2] & 42 min & 42 min \\
\midrule
\multirow{13}{*}{AT2} & $0.07$ & 25\,041 & 25\,496 [247] & 83.9 h & 1.6 h & n.r. & 23\,589 [242] & 429 h$^{*}$ & 9.6 h \\
 & $0.1$ & 8353 & 8328 [227] & 30.1 h & 1.6 h & n.r. & 7825 [224] & 142 h$^{*}$ & 10.9 h \\
 & $0.15$ & 2355 & 2374 [198] & 10.6 h & 1.5 h & n.r. & 2251 [185] & 54.9 h$^{*}$ & 8.8 h \\
 & $0.2$ & 943 & 956 [161] & 4.8 h & 1.3 h & 900 & 915 [155] & 26.5 h & 8.7 h \\
 & $0.25$ & 457 & 461 [132] & 2.7 h & 1.1 h & 440 & 447 [125] & 16.3 h & 7.5 h \\
 & $0.3$ & 251 & 252 [109] & 1.7 h & 1.0 h & 242 & 245 [100] & 10.9 h & 7.3 h \\
 & $0.4$ & 94 & 95 [61] & 47 min & 37 min & 91 & 92 [58] & 5.3 h & 4.4 h \\
 & $0.5$ & 43 & 43 [37] & 28 min & 27 min & 41 & 41 [34] & 3.3 h & 3.0 h \\
 & $0.6$ & 22 & 22 [22] & 21 min & 22 min & 21 & 21 [18] & 2.5 h & 2.2 h \\
 & $0.7$ & 12 & 12 [12] & 15 min & 15 min & 11 & 11 [11] & 1.6 h & 1.6 h \\
 & $0.8$ & 6 & 6 [6] & 10 min & 11 min & 6 & 6 [6] & 1.2 h & 1.2 h \\
 & $0.9$ & 3 & 3 [3] & 7 min & 7 min & 3 & 3 [3] & 44 min & 45 min \\
 & $0.98$ & 2 & 2 [2] & 11 min & 10 min & 1 & 1 [1] & 35 min & 33 min \\
\bottomrule
\end{tabular}
\end{table}

\begin{table}[!t]
\centering
\caption{SEN-T test: as Table~\ref{tab:cj_ct}, against the amplitude $u_{\max}$ in $10^{-3}\,\mathrm{mm}$.}
\label{tab:cj_sent}
\footnotesize\setlength{\tabcolsep}{2.6pt}
\begin{tabular}{llrrrrrrrr}
\toprule
 & & \multicolumn{4}{c}{fourth order} & \multicolumn{4}{c}{second order}\\
\cmidrule(lr){3-6}\cmidrule(lr){7-10}
 & $u_{\max}$ & \twoline{$N_{f}$}{cbc} & \twoline{$N_{f}$, CJ}{[res.]} & \twoline{time}{cbc} & \twoline{time}{CJ} & \twoline{$N_{f}$}{cbc} & \twoline{$N_{f}$, CJ}{[res.]} & \twoline{time}{cbc} & \twoline{time}{CJ}\\
\midrule
\multirow{10}{*}{AT1} & $0.5$ & 10\,521 & 10\,587 [248] & 2.8 h & 5 min & n.r. & 10\,385 [229] & 139 h$^{*}$ & 3.3 h \\
 & $0.75$ & 3032 & 3042 [246] & 54 min & 6 min & n.r. & 3032 [221] & 40.7 h$^{*}$ & 3.9 h \\
 & $1$ & 1244 & 1246 [195] & 28 min & 6 min & 1232 & 1240 [195] & 16.5 h & 4.2 h \\
 & $1.25$ & 618 & 625 [173] & 16 min & 6 min & 613 & 616 [174] & 10.8 h & 4.2 h \\
 & $1.5$ & 347 & 347 [146] & 11 min & 6 min & 345 & 346 [145] & 7.4 h & 4.1 h \\
 & $2.125$ & 113 & 113 [89] & 5 min & 4 min & 112 & 112 [92] & 3.7 h & 3.6 h \\
 & $2.5$ & 66 & 66 [66] & 3 min & 3 min & 66 & 66 [63] & 2.5 h & 2.5 h \\
 & $3$ & 36 & 36 [36] & 2 min & 2 min & 36 & 36 [36] & 2.3 h & 2.2 h \\
 & $3.5$ & 21 & 21 [22] & 1 min & 2 min & 22 & 22 [22] & 1.8 h & 1.8 h \\
 & $4$ & 14 & 14 [14] & 2 min & 2 min & 14 & 14 [14] & 1.7 h & 1.7 h \\
\midrule
\multirow{13}{*}{AT2} & $0.5$ & 8818 & 8821 [225] & 10.8 h & 27 min & n.r. & 9018 [229] & 130 h$^{*}$ & 3.4 h \\
 & $0.75$ & 2542 & 2557 [205] & 4.2 h & 30 min & n.r. & 2611 [217] & 37.8 h$^{*}$ & 3.7 h \\
 & $1$ & 1043 & 1047 [198] & 2.2 h & 35 min & 1065 & 1069 [199] & 15.4 h & 4.1 h \\
 & $1.25$ & 519 & 523 [171] & 1.4 h & 34 min & 530 & 538 [169] & 10.0 h & 4.3 h \\
 & $1.5$ & 292 & 293 [142] & 56 min & 33 min & 298 & 301 [141] & 6.9 h & 4.1 h \\
 & $2$ & 116 & 116 [98] & 29 min & 28 min & 118 & 119 [98] & 3.6 h & 3.6 h \\
 & $2.125$ & 95 & 95 [90] & 25 min & 27 min & 97 & 97 [87] & 3.1 h & 3.3 h \\
 & $2.25$ & 79 & 79 [76] & 21 min & 23 min & 81 & 81 [75] & 2.8 h & 3.0 h \\
 & $2.5$ & 56 & 56 [53] & 16 min & 16 min & 57 & 57 [53] & 2.2 h & 2.2 h \\
 & $2.75$ & 41 & 41 [41] & 14 min & 14 min & 42 & 42 [42] & 2.1 h & 2.1 h \\
 & $3$ & 31 & 31 [32] & 14 min & 14 min & 32 & 32 [32] & 2.1 h & 2.2 h \\
 & $3.5$ & 19 & 19 [19] & 12 min & 12 min & 19 & 19 [19] & 1.7 h & 1.7 h \\
 & $4$ & 12 & 12 [12] & 11 min & 10 min & 12 & 12 [12] & 1.5 h & 1.4 h \\
\bottomrule
\end{tabular}
\end{table}

\begin{figure}[!t]
\centering
\includegraphics[width=0.85\textwidth]{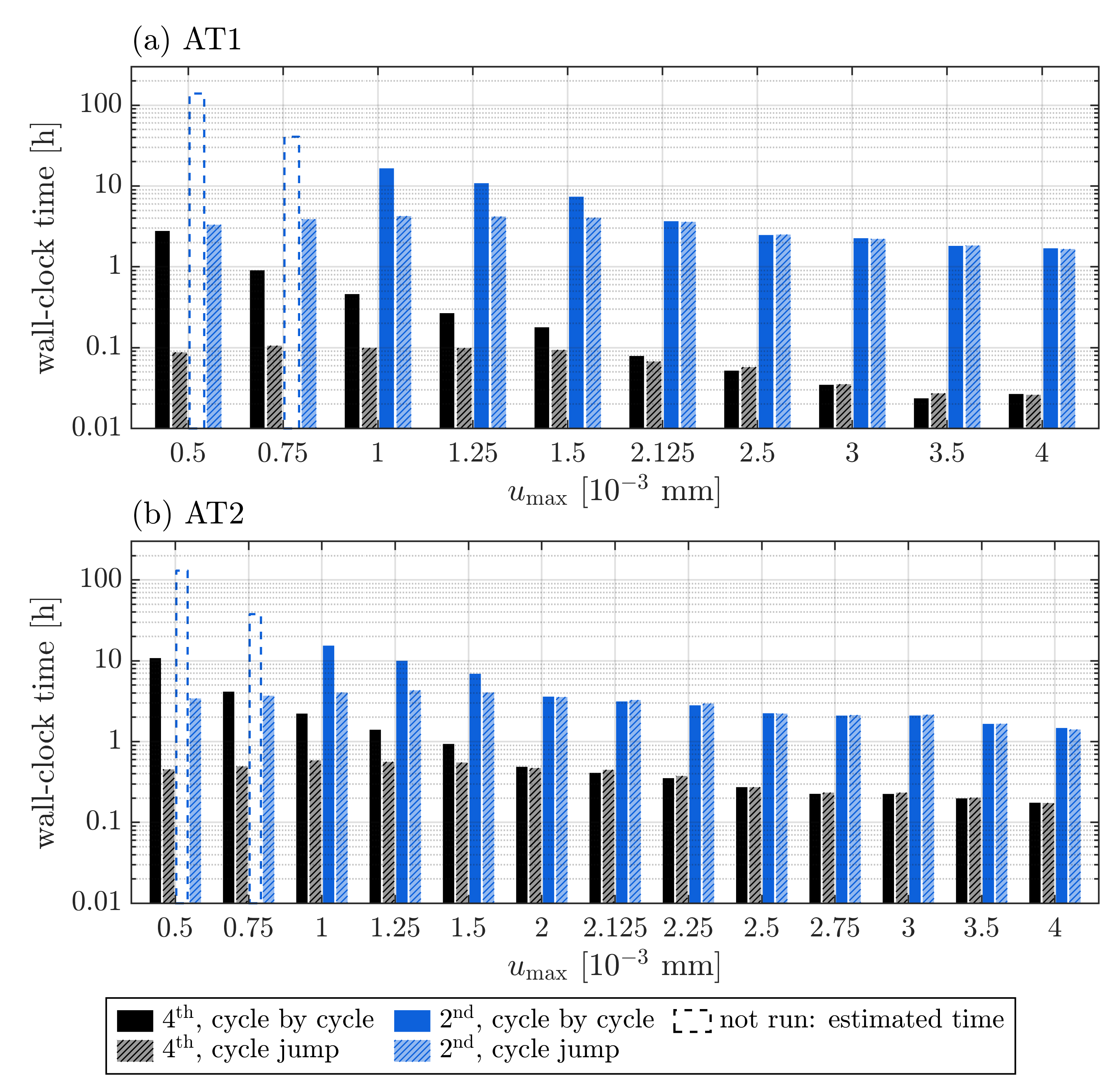}
\caption{{SEN-T test: wall-clock time of the complete analysis per amplitude, for the (a) AT1 and (b) AT2 models,
with the conventions of Fig.~\ref{fig:cj_times}; second order on $h=\ell_{0}/4$.}}
\label{fig:cj_sent_times}
\end{figure}

{The adaptive cycle-jump scheme of Heinzmann et al.~\cite{heinzmann2026acceleration} is applied as follows.
Only the history variable $\abar$ is extrapolated, at every quadrature point, cut cells included, by a
second-order Taylor expansion in the cycle number whose derivatives are backward finite differences over
the last $N_{s}=4$ resolved cycles; negative increments are discarded, so that $\abar$ does not decrease.
The jump $\Delta N$ is chosen so that a control variable $\Lambda$ grows by a target increment
$\Delta\bar\Lambda$, from a least-squares quadratic fit of $\Lambda$ over the last three blocks of resolved
cycles. Before the fatigue threshold is reached, $\Lambda=\max\abar$ and the jump lands on the threshold;
afterwards $\Lambda$ is the crack length and $\Delta\bar\Lambda=\ell_{0}/2$, the seeded crack being already
complete, so that the nucleation stage of~\cite{heinzmann2026acceleration} does not occur. A jump is
attempted only if $\Delta N\ge2$. Displacement and phase-field are not extrapolated: the cycle $N+\Delta N$
is solved with the extrapolated history held fixed (trial cycle), and the jump is rejected and reduced if
this cycle does not converge or if $\Lambda$ grows by more than $1.5\,\Delta\bar\Lambda$. Irreversibility is
preserved, since the phase-field of the trial cycle starts from that of cycle $N$ and the PSOR solver of
Sec.~\ref{ssec:slcp} admits only non-negative increments.

One adaptation is introduced. Just after the fatigue threshold is reached, the crack tip is nearly
stationary, the fit is degenerate and proposes jumps of up to $10^{6}$ cycles, which the trial cycle
rejects one after the other. The jump is therefore limited to $\Delta N\le\max(2\,\Delta N_{\mathrm{last}},N)$,
at most twice the previous jump or the current cycle count. In the Paris regime the fitted jumps
decrease and the limit is not active. The parameters are those of~\cite{heinzmann2026acceleration}:
$N_{s}=4$, $\lambda_{\mathrm{III}}=1$ and a trial-cycle bound of $1.5$.

Tables~\ref{tab:cj_ct} and~\ref{tab:cj_sent} report the lives and the wall-clock times of all the analyses,
cycle by cycle and with cycle jump, and Fig.~\ref{fig:cj_sent_times} the times of the SEN-T specimen.}

\FloatBarrier
\bibliographystyle{elsarticle-num}
\bibliography{bibliografia}

\end{document}